\documentclass[11pt,a4paper]{article}
\usepackage[margin=23mm,top=21mm,bottom=23mm]{geometry}
\usepackage{amsmath,amssymb,mathtools}
\usepackage{graphicx,pgfplots}
\usepackage{microtype}
\usepackage[hidelinks]{hyperref}
\pgfplotsset{compat=1.18}
\allowdisplaybreaks[1]
\newcommand{\ev}[1]{\left\langle #1\right\rangle}

\newcommand{\dd}{\mathrm{d}}
\newcommand{\ii}{\mathrm{i}}
\newcommand{\E}{\mathcal E}
\newcommand{\Jg}{\mathcal J}
\newcommand{\doi}[1]{\href{https://doi.org/#1}{\nolinkurl{#1}}}

\title{\textbf{Umbral Calculus, Monomiality and Kapteyn--Bessel Addition Theorems}}
\author{Giuseppe Dattoli$^{1,\dagger}$, Subuhi Khan$^{2,\dagger}$ and Roberto Ricci$^{1,\dagger}$\\[4pt]
\small $^{1}$ ENEA, Nuclear Department, Frascati Research Center,\\
\small Via E. Fermi 45, 00044 Frascati (Rome), Italy\\
\small $^{2}$ Department of Mathematics, Aligarh Muslim University, Aligarh 202002, India\\[2pt]
\small $^{\dagger}$ These authors contributed equally to this work.\\
\small Correspondence (G. Dattoli and R. Ricci): \href{mailto:pinodattoli@libero.it}{pinodattoli@libero.it}}
\date{}
\hypersetup{pdftitle={Umbral Calculus, Monomiality and Kapteyn-Bessel Addition Theorems},pdfauthor={Giuseppe Dattoli, Subuhi Khan, Roberto Ricci}}
\begin{document}
\maketitle
\begin{abstract}
The umbral representation of Bessel functions translates multiplication and addition theorems into identities involving Gaussian images and elementary exponential operators. Fixed-argument Bessel summations are treated using higher-order Hermite and Tricomi functions, whereas genuine Kapteyn series, in which order and argument grow together, are evaluated through Fourier analysis of the inverse Kepler map. We reconstruct classical first-kind sums, extend the argument to generalized multivariable Bessel functions, and establish a coefficientwise umbral correspondence with Jacobi theta functions for quadratic and weighted sums. Parseval's identity and Cauchy's integral formula provide independent evaluations, including a closed radical expression for a two-variable quadratic sum. A harmonic resolvent yields an umbral derivation of the Lerche--Newberger formula and connects it to incomplete-Bessel functions in linear plasma response. Composition of two conjugated resolvents leads to a projected bivariate kernel, a divided-difference reduction, and an addition formula with a single Gaussian umbral image. For the scalar projection, a common perpendicular Maxwellian average converts that image into an ordinary Gaussian. Finally, a nonpolynomial Bessel vacuum realizes the Weyl algebra. The results exemplify the permanence principle while distinguishing algebraic identities from the analytic conditions required for summation and integration.
\end{abstract}

\section{Introduction}

The theory of Bessel functions is an instructive meeting point of mathematical analysis, operational calculus and mathematical physics. The familiar generating function, recurrence relations and addition theorems have a twofold significance: they supply analytical tools for evaluating otherwise laborious sums, and they make explicit the relations between special functions and elementary algebraic operations. The theory of Neumann and Kapteyn expansions, developed in the classical literature \cite{watson,dlmf,kapteyn}, is particularly significant in this respect.

There are two distinct types of Bessel summation to be considered. In a Neumann-type expansion, such as a sum of $J_{mn}(x)$ over $n$, the order depends on the summation index but the argument remains fixed. In a Kapteyn expansion, a typical term is $J_n(nx)$; the order and argument grow together. The latter structure arises naturally in the Fourier analysis of elliptic motion: Kepler's equation relates mean and eccentric anomalies through a nonlinear change of angular variable, whose inversion introduces $J_n(nx)$ as Fourier coefficients. In electromagnetic radiation theory similar functions occur in the harmonic structure of radiation from accelerated relativistic charges. For several harmonics in a periodic phase, ordinary Bessel functions are replaced by generalized Bessel functions (GBFs) \cite{dtlm,tautz,korsch}. The 1998 investigation \cite{dtlm} established this generalization of Kapteyn expansions through a multivariable inverse Kepler equation.

In a complementary line of work, Dattoli, Migliorati and Srivastava \cite{dms} derived fixed-argument summation formulae using higher-order Hermite polynomials, generalized Tricomi functions and evolution operators. They also showed how a Laplace integral converts exponential generating functions into ordinary summation formulae. Their results indicate that a large class of sums can be reduced to the action of an elementary operator on the Bessel function of order zero. The aim of the present article is to connect this approach with the indicial umbral description of Bessel functions \cite{babusci}, and then to explain precisely how the Kapteyn problem calls for a different but complementary operation. In particular, the umbral image is useful for multiplication, addition, and the formulation of a theta-function correspondence, whereas Fourier inversion gives the most direct route to analytic evaluation of genuine Kapteyn series.

This distinction also addresses an issue of general interest in umbral methods: the same formal identity can persist under symbolic replacement, but an identity involving infinite sums or improper integrals requires independent convergence arguments. The formal algebraic approach to umbral calculus \cite{roman} and the analytic requirements of the present reciprocal-gamma functional must therefore be distinguished. We first specify the formalism, then use it to reconstruct multiplication and addition relations. The fixed-argument results of \cite{dms} furnish the transition to Kapteyn series; the theorem of \cite{dtlm} is subsequently recovered and complemented by quadratic and weighted identities. We then address the harmonic resolvent sums of Lerche and Newberger, which occur in magnetized-plasma response \cite{lerche66,newberger,stix}, using the same Gaussian and finite-convolution technique. We also relate the harmonic resolvent to the incomplete-Bessel functions used in the linear plasma susceptibility \cite{ricciLinear} and show how two such resolvents enter the first nonlinear Vlasov--Maxwell response \cite{ricciNonlinear}. We finally discuss a Bessel realization of monomiality beyond elementary polynomial families.

\section{Mathematical methods: umbral representation and multiplication theorem}
\label{sec:umbral}
In this section we fix the formalism used below to derive closed-form Bessel multiplication and addition formulae. The basic device is an evaluation functional that converts powers of an auxiliary symbol into prescribed numerical coefficients. For a formal symbol $c$, define the linear map $\E$ by
\begin{equation}
 \E(c^\mu)=\frac{1}{\Gamma(1+\mu)},\qquad
 \ev{F(c)}\equiv\E(F(c)).
 \label{eq:eval}
\end{equation}
For finite sums the definition is extended by linearity; for a power series the bracket means the sum of the evaluated coefficients whenever that series converges. Here $1/\Gamma$ is the entire reciprocal gamma function, so negative integral powers have well-defined (zero) moments when needed. The bracket is neither a scalar product nor a statistical expectation. In particular, $\ev{c^2}=1/2$ whereas $\ev{c}^2=1$. It is important not to factor a bracket without justification.

An equivalent indicial notation, standard in the umbral treatment of Bessel functions \cite{babusci}, uses a vacuum $\varphi_0$ and a formal shift $\widehat c$ such that
\begin{equation}
 \widehat c^\mu\varphi_0=\frac{1}{\Gamma(1+\mu)},\qquad
 \widehat c^\alpha\widehat c^\beta\varphi_0
 =\widehat c^{\alpha+\beta}\varphi_0.
\end{equation}
For example one may take $\varphi(s)=1/\Gamma(s+1)$, shift its argument by $\mu$, and evaluate at $s=0$ only at the end. Thus the power $c^\mu$ in \eqref{eq:eval} records a shift, not an ordinary numerical parameter.

The power series of the Bessel function of the first kind is
\begin{equation}
 J_\nu(x)=\sum_{k=0}^\infty
 \frac{(-1)^k(x/2)^{\nu+2k}}{k!\,\Gamma(\nu+k+1)}.
 \label{eq:bessel}
\end{equation}
On inserting \eqref{eq:eval}, this takes the remarkably compact form
\begin{equation}
 J_\nu(x)=\ev{(xc/2)^\nu\exp(-cx^2/4)}.
 \label{eq:umb}
\end{equation}
The equality follows by expanding the exponential and evaluating the resulting powers $c^{\nu+k}$. A consistent branch of $x^\nu$ is understood for nonintegral $\nu$. In particular,
\begin{equation}
 J_0(x)=\ev{\exp(-cx^2/4)} .
 \label{eq:umb0}
\end{equation}
In this sense the Gaussian is the \emph{umbral image} of the Bessel function: its Taylor coefficients become Bessel coefficients after multiplication by the reciprocal gamma moments. The usefulness of the image is that operations on a Gaussian can be performed before evaluating the symbol.

As a first example consider a change of scale $x\mapsto\lambda x$. Since the two exponents commute at the formal level, we factor
\begin{equation}
 \begin{aligned}
 J_\nu(\lambda x)
 &=\lambda^\nu\ev{(xc/2)^\nu e^{-cx^2/4}
                       e^{(1-\lambda^2)cx^2/4}}\\
 &=\lambda^\nu\sum_{r=0}^\infty
 \frac{[(1-\lambda^2)x/2]^r}{r!}
 \ev{(xc/2)^{\nu+r} e^{-cx^2/4}} .
 \end{aligned}
 \label{eq:scaleproof}
\end{equation}
The second line is obtained by expanding the last factor and using $(cx^2/4)^r=(x/2)^r(xc/2)^r$. From \eqref{eq:umb} we obtain the multiplication theorem
\begin{equation}
 \boxed{J_\nu(\lambda x)=\lambda^\nu
 \sum_{r=0}^\infty\frac{[(1-\lambda^2)x/2]^r}{r!}J_{\nu+r}(x).}
 \label{eq:mult}
\end{equation}
For fixed finite $x$ and $\lambda$ the expanded double series converges absolutely (with consistent branches, and by continuity at removable singularities); the factorials of the increasing orders ensure convergence. We may therefore regroup its terms. Formula \eqref{eq:mult} illustrates the principle of permanence of formal properties in a precise sense: the elementary exponential factorization, followed by linear evaluation, produces a nontrivial identity between Bessel functions. We shall use the same strategy for addition, where the additional step is identification of a product of two independently evaluated series.

\section{Addition theorem and Neumann sum rules}
\label{sec:add}
A particularly important application concerns Bessel functions depending on the distance between two planar vectors. For real $x,y$ and angle $\theta$, let $R^2=x^2+y^2-2xy\cos\theta$. The addition theorem expresses $J_0(R)$ as a Fourier sum of products of Bessel functions of the individual lengths. This provides a natural link between Gaussian factorization, Bessel products and harmonic analysis, and will be used to formulate the second-kind Kapteyn sums.

From \eqref{eq:umb0} the cosine rule gives
\begin{equation}
 J_0(R)=\ev{e^{-c(x^2+y^2)/4}e^{cxy\cos\theta/2}} .
 \label{eq:addfac}
\end{equation}
The generating function for the modified Bessel functions is
\begin{equation}
 e^{z\cos\theta}=\sum_{n\in\mathbb Z} I_n(z)e^{\ii n\theta},
 \qquad I_n(z)=\sum_{k\geq0}\frac{(z/2)^{n+2k}}{k!(n+k)!}
 \quad(n\geq0).
\end{equation}
We use it formally at $z=cxy/2$. Consequently
\begin{equation}
 J_0(R)=\sum_{n\in\mathbb Z}e^{\ii n\theta}
 \ev{e^{-c(x^2+y^2)/4} I_n(cxy/2)} .
 \label{eq:addcoef}
\end{equation}
To recognize the coefficient, expand $e^{-cx^2/4}$, $e^{-cy^2/4}$ and $I_n(cxy/2)$ separately. Put $X=x/2$, $Y=y/2$. For $n\geq0$, terms in $X^{n+2p}Y^{n+2q}$ have indices $p-k$, $q-k$ in the two Gaussian factors and index $k$ in $I_n$. Their common power of $c$ is $n+p+q$. Evaluating it, we find the coefficient
\begin{equation}
 \frac{(-1)^{p+q}}{(n+p+q)!}
 \sum_{k=0}^{\min(p,q)}
 \frac{1}{k!(n+k)!(p-k)!(q-k)!}.
 \label{eq:coef}
\end{equation}
The finite combinatorial sum is the Vandermonde convolution in disguise. Recall \cite{riordan,gkp,srivman}
\begin{equation}
 \sum_k\binom{a}{k}\binom{b}{r-k}=\binom{a+b}{r}.
 \label{eq:vand}
\end{equation}
For nonnegative integral $a,b$ it follows by taking the coefficient of $t^r$ in $(1+t)^a(1+t)^b=(1+t)^{a+b}$. Terms outside the binomial ranges vanish. With $a=p$, $b=n+q$, $r=q$,
\begin{equation}
 \begin{aligned}
 \sum_k\frac{1}{k!(n+k)!(p-k)!(q-k)!}
 &=\frac{1}{p!(n+q)!}\sum_k\binom pk\binom{n+q}{q-k}\\
 &=\frac{(n+p+q)!}{p!q!(n+p)!(n+q)!}.
 \end{aligned}
\end{equation}
Thus \eqref{eq:coef} becomes precisely the coefficient in $J_n(x)J_n(y)$, as follows directly by multiplying the two series \eqref{eq:bessel}. Negative orders follow from $I_{-n}=I_n$ and $J_{-n}=(-1)^nJ_n$. This coefficientwise proof is justified by absolute convergence: at fixed $x,y$ the Bessel product series decays factorially in the order, and the expansions in $X,Y$ converge absolutely on compact sets. We obtain the classical addition theorem \cite{watson,dlmf,babusci}
\begin{equation}
 \boxed{J_0\!\left(\sqrt{x^2+y^2-2xy\cos\theta}\right)
 =\sum_{n\in\mathbb Z}J_n(x)J_n(y)e^{\ii n\theta}.}
 \label{eq:add}
\end{equation}

The following particular cases are familiar Bessel sum rules (often discussed in connection with Neumann summation):
\begin{align}
 J_0(x-y)&=J_0(x)J_0(y)+2\sum_{n\geq1}J_n(x)J_n(y),
 \label{eq:neumann1}\\
 1&=J_0^2(x)+2\sum_{n\geq1}J_n^2(x),
 \label{eq:neumann2}\\
 J_0(2x\sin\theta)&=\sum_{n\in\mathbb Z}J_n^2(x)e^{2\ii n\theta}.
 \label{eq:equaladd}
\end{align}
In the last formula $y=x$ and the angle in \eqref{eq:add} is $2\theta$. The square identity \eqref{eq:neumann2} expresses the normalization of Bessel Fourier amplitudes, for example in the spectrum of a phase-modulated wave. Equation \eqref{eq:equaladd}, which isolates the squares through Fourier inversion, will be the starting point of the theta-function construction.

We stress that the common symbol $c$ in \eqref{eq:addfac} represents a \emph{single} Bessel function before expansion. A generic product $J_0(x)J_0(y)$ instead requires independent symbols $c_1,c_2$ with $\ev{c_1^p c_2^q}=1/(p!q!)$. It is the Vandermonde calculation, not multiplicativity of evaluation, that enables the passage from one common symbol to the Bessel product in \eqref{eq:addcoef}. This distinction becomes still more significant in infinite summation.

\section{From fixed-argument summations to Kapteyn series}
\label{sec:fixed}
\subsection{The operational method for a fixed Bessel argument}

Before treating the coupled order--argument case, it is useful to recover the operational structure underlying the summations of \cite{dms}. Introduce the Tricomi--Bessel functions
\begin{equation}
 C_n(w)=w^{-n/2}J_n(2\sqrt w)=
 \sum_{k\geq0}\frac{(-w)^k}{k!(n+k)!}
 =\ev{c^ne^{-cw}},\qquad n=0,1,\ldots.
 \label{eq:tric}
\end{equation}
Their derivatives satisfy $\partial_w^m C_n(w)=(-1)^m C_{n+m}(w)$, immediately from the series. In particular, at $w=x^2/4$, $J_{mn}(x)=(x/2)^{mn}C_{mn}(w)$. Let $m$ be a positive integer and let $s=(-1)^m(x/2)^m t$. The exponential generating function is thus
\begin{equation}
 \begin{aligned}
 G_m(x,t)&=\sum_{n\geq0}\frac{t^n}{n!}J_{mn}(x)\\
 &=\left.e^{s\partial_w^m} C_0(w)\right|_{w=x^2/4,\ s=(-1)^m(x/2)^m t}.
 \end{aligned}
 \label{eq:operG}
\end{equation}
The parameter $s$ is held constant during differentiation. This explains why higher-order Hermite (Kamp\'e de F\'eri\'et--Gould--Hopper) polynomials enter naturally: by their operational definition,
\begin{equation}
 H_k^{(m)}(w,s)=e^{s\partial_w^m}w^k
 =k!\sum_{r=0}^{\lfloor k/m\rfloor}
 \frac{s^r w^{k-mr}}{r!(k-mr)!}.
 \label{eq:hermite}
\end{equation}
Indeed, expanding $C_0$ in powers of $w$ and using \eqref{eq:hermite}, or equivalently applying the umbral image directly, gives
\begin{equation}
 \begin{aligned}
 {}_H C_0(w,s;m)&=\sum_{k\geq0}\frac{(-1)^k H_k^{(m)}(w,s)}{(k!)^2}
 =\ev{\exp[-cw+s(-c)^m]},\\
 G_m(x,t)&={}_H C_0\!\left(\frac{x^2}{4},(-1)^m(x/2)^m t;m\right).
 \end{aligned}
 \label{eq:hc}
\end{equation}
This recovers the main formula of \cite[Eq.~(14)]{dms} and supplies its indicial umbral interpretation. For $m=1$ the operator in \eqref{eq:operG} is a translation, so that
\begin{equation}
 \sum_{n\geq0}\frac{t^n}{n!}J_n(x)=C_0(x^2/4-xt/2)=J_0(\sqrt{x^2-2xt}).
 \label{eq:translation}
\end{equation}
This is a fixed-argument generating function; it is not a Kapteyn sum.

The ordinary generating function replaces the exponential operator by a resolvent. Using the Laplace representation discussed in \cite[Sec.~3]{dms}, one finds
\begin{equation}
 \begin{aligned}
 \sum_{n\geq0}t^nJ_{mn}(x)
 &=\left.(1-s\partial_w^m)^{-1}C_0(w)\right|_{w=x^2/4,\ s=(-1)^m(x/2)^mt}\\
 &=\left.\int_0^\infty e^{-v}{}_HC_0(w,vs;m)\,\dd v\right|_{w=x^2/4,\ s=(-1)^m(x/2)^mt}.
 \end{aligned}
 \label{eq:resolvent}
\end{equation}
The equality on this seed follows by integrating the expansion of the exponential: $\int_0^\infty e^{-v}v^n\dd v=n!$. In particular the derivative series is absolutely integrable term by term, since $|C_{mn}(w)|\leq e^{|w|}/(mn)!$. No general bounded inverse on an unspecified function space is assumed. The polynomial family associated with this resolvent is
\begin{equation}
 e_k^{(m)}(w,s)=\int_0^\infty e^{-v}H_k^{(m)}(w,vs)\,\dd v
 =k!\sum_{r=0}^{\lfloor k/m\rfloor}\frac{s^r w^{k-mr}}{(k-mr)!}.
\end{equation}
This is the truncated-exponential structure in \cite{dms}. Equations \eqref{eq:hc} and \eqref{eq:resolvent} exemplify a useful general lesson: the fixed-argument sums can be computed by acting with functions of an order-raising operator on one Bessel seed.

\subsection{The additional difficulty of Kapteyn series}

A Kapteyn series of the first kind has the general form $K(x,t)=\sum_{n\geq1}a_nt^nJ_n(nx)$. We introduce a generating function for its coefficients, $A(t)=\sum_{n\geq1}a_nt^n$. Direct umbral substitution gives
\begin{equation}
 K(x,t)=\sum_{n\geq1}a_nt^n\ev{(nxc/2)^n e^{-cn^2x^2/4}}.
 \label{eq:directkap}
\end{equation}
Unlike the fixed-argument problem, the powers $n^n$ and the quadratic dependence $n^2$ in the exponential depend on the very index which must be raised. A constant translation or a fixed-order evolution operator therefore does not accomplish the resummation in general.

The Euler operator $E=t\partial_t$ is nevertheless a useful bookkeeping device because $E^r t^n=n^rt^n$. If $B(z,t)=\sum_{n\geq1}a_nt^n J_n(z)$, Taylor expansion in $z$ first gives the exact coefficientwise formula
\begin{equation}
 K(x,t)=\left.\sum_{r\geq0}\frac{x^r}{r!}E^r\partial_z^r B(z,t)\right|_{z=0}.
 \label{eq:euler}
\end{equation}
For each fixed $n$, the right-hand side is the Taylor series of $J_n(z)$ at $z=nx$. Interchanging the sums for arbitrary $a_n$ requires further convergence conditions; this expression is primarily an operational characterization.

An analytic route follows from the integer-order Fourier representation of the Bessel function:
\begin{equation}
 J_n(nx)=\frac{1}{2\pi}\int_{-\pi}^{\pi}
 e^{-\ii n(\theta-x\sin\theta)}\,\dd\theta.
 \label{eq:fourierB}
\end{equation}
Since the exponential has modulus one for real $x,\theta$, absolute convergence of $A$ at $|t|$ allows the interchange of its sum with the integral, giving
\begin{equation}
 K(x,t)=\frac{1}{2\pi}\int_{-\pi}^{\pi}
 A\big(t e^{-\ii(\theta-x\sin\theta)}\big)\,\dd\theta .
 \label{eq:generalA}
\end{equation}
The phase in \eqref{eq:fourierB} points toward a different mechanism: a nonlinear map of angular variables generates precisely the required dependence on $n$. We now exploit this observation in order to resum the series at $t=1$ without assuming absolute convergence of the coefficient series $A(1)$.

\section{First-kind Kapteyn series and the inverse Kepler map}
\label{sec:kepler}
In the classical problem of elliptic motion \cite{colwell,watson}, $u$ denotes the mean anomaly, $\theta$ the eccentric anomaly and $x$ the orbital eccentricity. Kepler's equation relates them by
\begin{equation}
 u=\theta-x\sin\theta.
 \label{eq:kepler}
\end{equation}
The inverse has central importance in celestial mechanics, because $u$ increases linearly in time while orbital position is expressed through $\theta$. From the Bessel perspective, \eqref{eq:kepler} is also a nonlinear reparametrization of the periodic phase of \eqref{eq:fourierB}. This is the reason for using the locution \emph{inverse Kepler map} even when the variable $x$ is not an eccentricity in a physical problem.

For real $|x|<1$ the derivative $h(\theta)=1-x\cos\theta$ is strictly positive, and $u(\pm\pi)=\pm\pi$. Consequently the map has a smooth inverse $\theta(u)$ and its inverse Jacobian
\begin{equation}
 g(u)=\frac{\dd\theta}{\dd u}
 =\frac{1}{1-x\cos\theta(u)}
 \label{eq:jac}
\end{equation}
is periodic, positive and even. It is the local stretching of the angular variable. In order to find its Fourier coefficients $b_n$, start from the definition
\begin{equation}
 b_n=\frac{1}{2\pi}\int_{-\pi}^{\pi}g(u)e^{-\ii nu}\,\dd u .
\end{equation}
The substitution $u=\theta-x\sin\theta$ gives $g(u)\dd u=\dd\theta$; hence the Jacobian cancels and the integrand acquires exactly the phase of \eqref{eq:fourierB}:
\begin{equation}
 b_n=\frac{1}{2\pi}\int_{-\pi}^{\pi}
 e^{-\ii n(\theta-x\sin\theta)}\,\dd\theta=J_n(nx).
 \label{eq:coefficient}
\end{equation}
The zero coefficient is $1$, and $b_{-n}=b_n$ (for integers $n$, $J_{-n}(-nx)=J_n(nx)$). Smooth periodicity implies Fourier coefficients decreasing faster than any power, so the Fourier sum and all its termwise derivatives converge uniformly. Therefore
\begin{equation}
 g(u)=1+2\sum_{n\geq1}J_n(nx)\cos(nu).
 \label{eq:gfourier}
\end{equation}
At $u=0$ we have $\theta=0$ and $g(0)=1/(1-x)$. This establishes the well-known Kapteyn sum
\begin{equation}
 \boxed{K_1(x)\equiv\sum_{n\geq1}J_n(nx)=\frac{x}{2(1-x)},\qquad |x|<1.}
 \label{eq:K1}
\end{equation}
At $u=\pi$ the inverse is $\theta=\pi$, giving the complementary alternating sum
\begin{equation}
 \sum_{n\geq1}(-1)^nJ_n(nx)=-\frac{x}{2(1+x)} .
 \label{eq:alt}
\end{equation}
Integrating \eqref{eq:gfourier} from the origin we also reconstruct the inverse Kepler equation itself:
\begin{equation}
 \theta(u)=u+2\sum_{n\geq1}\frac{J_n(nx)}{n}\sin(nu).
 \label{eq:inverse}
\end{equation}
The role of the Bessel harmonics is thus explicit: they are the coefficients of the periodic correction to the linear motion and of its Jacobian. These are classical results \cite{watson,colwell,tautz}, now connected with the umbral and generating-function viewpoint of Secs.~\ref{sec:umbral}--\ref{sec:fixed}.

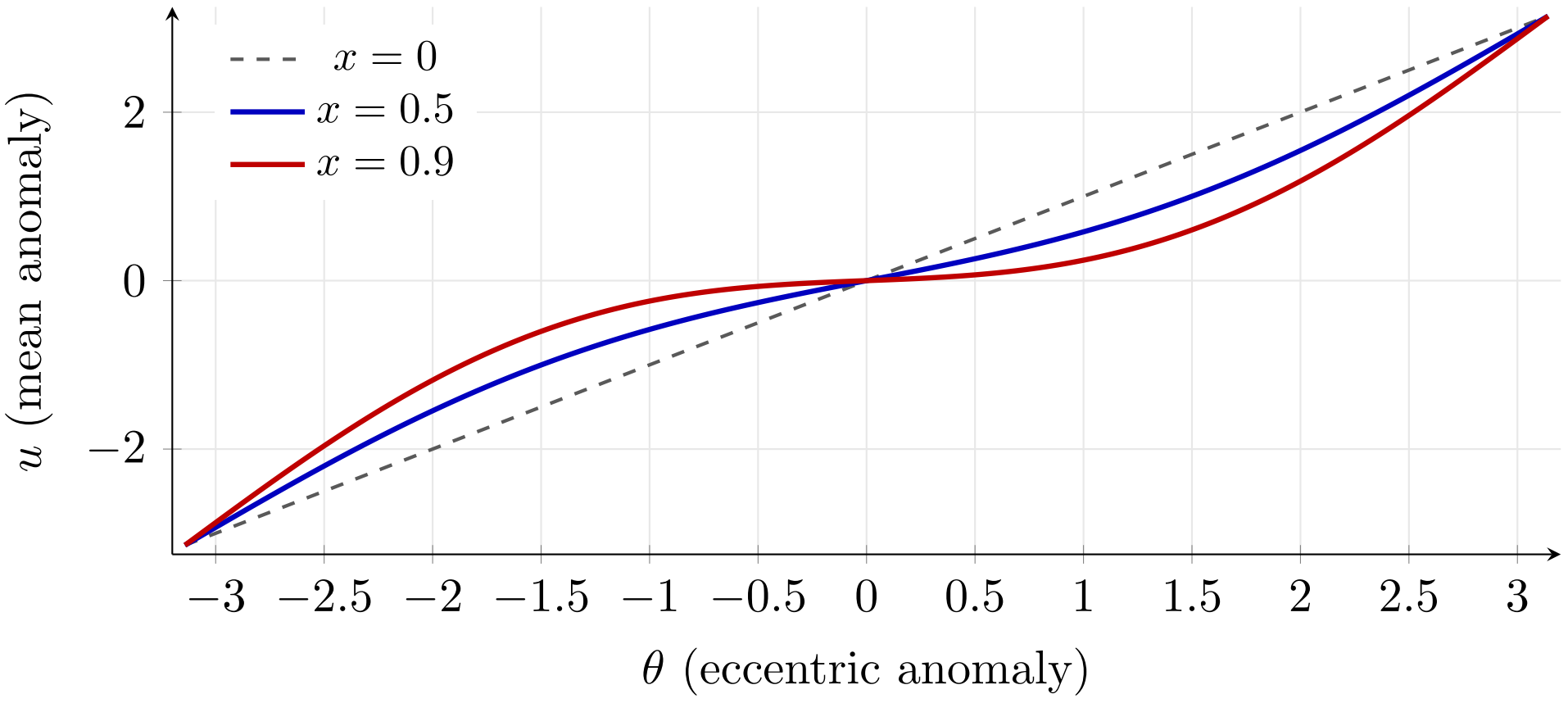
\begin{figure}[htbp]
\centering
\begin{tikzpicture}
\begin{axis}[width=.78\linewidth,height=6.0cm,axis lines=left,xmin=-3.2,xmax=3.2,ymin=-3.25,ymax=3.25,
xlabel={$\theta$ (eccentric anomaly)},ylabel={$u$ (mean anomaly)},grid=major,grid style={gray!18},legend pos=north west,
legend style={draw=none,fill=white,font=\small},samples=201,domain=-pi:pi]
\addplot[black!65,dashed,thick]{x};\addlegendentry{$x=0$}
\addplot[blue!75!black,very thick]{x-0.5*sin(deg(x))};\addlegendentry{$x=0.5$}
\addplot[red!75!black,very thick]{x-0.9*sin(deg(x))};\addlegendentry{$x=0.9$}
\end{axis}
\end{tikzpicture}
\caption{The Kepler map $u=\theta-x\sin\theta$. The increasingly flat slope at $\theta=0$ implies an increasingly large inverse Jacobian $g(0)=1/(1-x)$, which is exactly the quantity resummed by the first-kind Bessel series.}
\label{fig:kepler}
\end{figure}
Figure~\ref{fig:kepler} makes the origin of the apparent singularity in \eqref{eq:K1} transparent. For $x=0$ the map is linear and all nonzero-order coefficients vanish. Increasing $x$ reduces the slope near the origin; in the limiting case $x\to1^-$ the inverse map becomes singular there. The Bessel harmonics collectively reconstruct this local stretching. For example, at $x=0.5$ their sum is $1/2$, whereas at $x=0.9$ it is $4.5$. This physical and geometric interpretation is important: the rational sum is not an accidental algebraic simplification but a consequence of an invertible phase map.

The result suggests two directions of extension. First one may replace the single sine with an arbitrary finite sum of harmonics, giving rise to GBFs. Second one may investigate not just the value of the Jacobian at a point but its mean square and the mean squares of its derivatives. The latter leads to Kapteyn series of the second kind.

\section{Generalized Bessel functions and multivariable Kapteyn series}
\label{sec:multi}
When the phase of a periodic wave contains higher harmonics, the product of exponentials in its generating function naturally gives a family of multivariable Bessel coefficients. The generalization is therefore not merely an additional parameter in an ordinary Bessel function: it retains the Fourier character of the function while describing harmonic mixing. The Fourier theory of multivariable Bessel functions is discussed in \cite{dtlm,korsch}.

For real parameters $\boldsymbol{x}=(x_1,\ldots,x_m)$ and positive integer harmonics $\boldsymbol{p}=(p_1,\ldots,p_m)$ define
\begin{equation}
 \exp\!\left(\ii\sum_{j=1}^m x_j\sin(p_j\theta)\right)
 =\sum_{n\in\mathbb Z}\Jg_n^{(\boldsymbol p)}(\boldsymbol x)e^{\ii n\theta}.
 \label{eq:gbfgf}
\end{equation}
If $p_j=j$ we omit the superscript. Fourier inversion gives
\begin{equation}
 \Jg_n^{(\boldsymbol p)}(\boldsymbol x)=\frac{1}{2\pi}
 \int_{-\pi}^{\pi}
 \exp\!\left(\ii\sum_j x_j\sin(p_j\theta)-\ii n\theta\right)\dd\theta .
 \label{eq:gbfint}
\end{equation}
The integral is real for real arguments, since the phase is odd under $\theta\mapsto-\theta$. Expanding the factors in ordinary Fourier--Bessel series and identifying the net harmonic gives
\begin{equation}
 \Jg_n^{(\boldsymbol p)}(\boldsymbol x)=
 \sum_{\substack{k_1,\ldots,k_m\in\mathbb Z\\ \sum_j p_jk_j=n}}
 \prod_{j=1}^{m}J_{k_j}(x_j).
 \label{eq:gbfprod}
\end{equation}
In the two-variable case ($p_1=1,p_2=2$), the condition $k_1+2k_2=n$ yields
\begin{equation}
 \Jg_n(x,y)=\sum_{k\in\mathbb Z}J_{n-2k}(x)J_k(y).
 \label{eq:gbf2}
\end{equation}
For three arguments ($p_j=j$), the condition is $k_1+2k_2+3k_3=n$ and the resulting double series is
\begin{equation}
 \Jg_n(x,y,z)=\sum_{k,\ell\in\mathbb Z}
 J_{n-2k-3\ell}(x)J_k(y)J_\ell(z).
 \label{eq:gbf3}
\end{equation}
Their identification as Fourier coefficients makes the transition to Kapteyn series straightforward. Consider the generalized Kepler map
\begin{equation}
 u=\theta-\sum_{j=1}^m x_j\sin(p_j\theta),\qquad
 h(\theta)=\frac{\dd u}{\dd\theta}=1-\sum_{j=1}^m p_jx_j\cos(p_j\theta).
 \label{eq:multimap}
\end{equation}
Assume $h(\theta)>0$ for all angles; a convenient sufficient condition is $\sum_j p_j|x_j|<1$. Then the inverse exists on the circle, the inverse Jacobian $g(u)=1/h(\theta(u))$ is smooth and even, and its Fourier coefficients are obtained by exactly the same change of variables as \eqref{eq:coefficient}:
\begin{equation}
 \frac{1}{2\pi}\int_{-\pi}^{\pi}g(u)e^{-\ii nu}\dd u
 =\frac{1}{2\pi}\int_{-\pi}^{\pi}
 e^{-\ii n\theta+\ii n\sum_j x_j\sin(p_j\theta)}\dd\theta
 =\Jg_n^{(\boldsymbol p)}(n\boldsymbol x).
\end{equation}
As before, $g$ is even with mean unity, and the Fourier series is
\begin{equation}
 g(u)=1+2\sum_{n\geq1}\Jg_n^{(\boldsymbol p)}(n\boldsymbol x)\cos(nu).
 \label{eq:gmult}
\end{equation}
Upon evaluating at the two endpoints $u=0,\pi$, we recover the generalized first-kind Kapteyn expansions of \cite[Eqs.~(21)--(23)]{dtlm}:
\begin{align}
 1+2\sum_{n\geq1}\Jg_n^{(\boldsymbol p)}(n\boldsymbol x)
 &=\frac{1}{1-\sum_j p_j x_j},
 \label{eq:mfirst}\\
 1+2\sum_{n\geq1}(-1)^n\Jg_n^{(\boldsymbol p)}(n\boldsymbol x)
 &=\frac{1}{1-\sum_j(-1)^{p_j}p_jx_j}.
 \label{eq:malternate}
\end{align}
Adding or subtracting the two identities selects the even- or odd-order harmonics. This explains the connection with the parity identities in the earlier work, without having to resummate the GBF product expansions individually.

For consecutive harmonics the two- and three-variable examples are, respectively,
\begin{align}
 \sum_{n\geq1}\Jg_n(nx,ny)
 &=\frac{x+2y}{2(1-x-2y)},\\
 \sum_{n\geq1}\Jg_n(nx,ny,nz)
 &=\frac{x+2y+3z}{2(1-x-2y-3z)},
 \label{eq:m3}
\end{align}
under the positivity condition of \eqref{eq:multimap}. The factors $2$ and $3$ in the denominators are not arbitrary: they arise from differentiating the second and third harmonics of the phase. As a check the two- and three-variable results reduce to \eqref{eq:K1} when the additional amplitudes vanish.

Integration of \eqref{eq:gmult} provides the multivariable counterpart of \eqref{eq:inverse}. Moreover, two derivatives of \eqref{eq:gmult} give a weighted sum whose value is directly linked to the local curvature of the inverse Jacobian. Since $\dd/\dd u=h^{-1}\dd/\dd\theta$,
\begin{equation}
 g''(u)=-\frac{h''(\theta)}{h^4(\theta)}
        +\frac{3[h'(\theta)]^2}{h^5(\theta)} .
\end{equation}
At $u=0$, $h'(0)=0$ and $h''(0)=\sum_j p_j^3x_j$. Equating the derivative to the Fourier-series result therefore gives
\begin{equation}
 \sum_{n\geq1}n^2\Jg_n^{(\boldsymbol p)}(n\boldsymbol x)
 =\frac{\sum_j p_j^3x_j}{2(1-\sum_j p_jx_j)^4}.
 \label{eq:mweighted}
\end{equation}
This recovers a further weighted identity discussed in \cite{dtlm}. It also prepares the treatment of quadratic weighted sums, where differentiation is combined with Parseval's identity rather than pointwise evaluation.

\section{Second-kind Kapteyn series: from addition theorems to theta functions}
\label{sec:theta}
The addition theorem supplies a relation involving the square of a Bessel amplitude at a fixed argument. It can therefore be combined with a resummation in which the argument itself grows with the order. Such series are traditionally called Kapteyn series of the second kind. More generally the literature also considers products of two Bessel functions with different orders or arguments \cite{tautz}; here we focus on the quadratic case
\begin{equation}
 K_2(x)\equiv\sum_{n\geq1}J_n^2(nx).
 \label{eq:K2def}
\end{equation}
Whereas the first-kind series sums amplitudes, the quadratic series sums their squares and is naturally associated with spectral intensities. It is important to distinguish this from the fixed-argument normalization \eqref{eq:neumann2}; the latter cannot be used directly, because every term in \eqref{eq:K2def} has a different argument.

\subsection{Umbral theta representation}

Our procedure starts from the equal-argument addition theorem \eqref{eq:equaladd}. To isolate the coefficient at index $n$, multiply by $e^{-2\ii n\theta}$ and integrate over one period $[0,\pi]$ of this Fourier series. The integrals of $e^{2\ii(k-n)\theta}$ are $\pi\delta_{kn}$. The integrand is symmetric under $\theta\mapsto\pi-\theta$, so its sine component integrates to zero. Therefore
\begin{equation}
 \begin{aligned}
 J_n^2(z)&=\frac{1}{\pi}\int_0^\pi J_0(2z\sin\theta)\cos(2n\theta)\,\dd\theta,\\
 J_n^2(nx)&=\frac{1}{\pi}\int_0^\pi
 \ev{e^{-cn^2x^2\sin^2\theta}}\cos(2n\theta)\,\dd\theta.
 \end{aligned}
 \label{eq:quadcoeff}
\end{equation}
The second line is obtained only after the Fourier coefficient has been identified, substituting $z=nx$ and making use of \eqref{eq:umb0}. Here the bracket is applied to a single Gaussian with a fixed integer $n$. This expression suggests a link with the Jacobi theta function, since the argument dependence in the Kapteyn series, after the addition theorem, has become a Gaussian in the integer index.

The third Jacobi theta function, in the nome convention of \cite{ww,lawden}, is defined by
\begin{equation}
 \vartheta_3(\phi,q)
 =\sum_{n\in\mathbb Z}q^{n^2}e^{2\ii n\phi}
 =1+2\sum_{n\geq1}q^{n^2}\cos(2n\phi),
 \qquad |q|<1 .
 \label{eq:theta}
\end{equation}
Its characteristic coefficient $q^{n^2}$ precisely matches the $n^2$ in the Gaussian of \eqref{eq:quadcoeff}. Introduce the Gaussian Abel regulator $0<\rho<1$ and define
\begin{equation}
 S_\rho(x)=\sum_{n\geq1}\rho^{n^2}J_n^2(nx).
 \label{eq:reg}
\end{equation}
Inserting \eqref{eq:quadcoeff} yields an integrand containing
$\sum_{n\geq1}\rho^{n^2}\ev{\exp(-cn^2x^2\sin^2\theta)}\cos(2n\theta)$.
To identify it with \eqref{eq:theta} we formally set $q=\rho e^{-cx^2\sin^2\theta}$, so that before umbral evaluation
$q^{n^2}=\rho^{n^2}\exp(-cn^2x^2\sin^2\theta)$.
Subtracting the $n=0$ term of the theta function, we arrive at
\begin{equation}
 \boxed{S_\rho(x)=\frac{1}{2\pi}\int_0^\pi
 \ev{\vartheta_3(\theta,\rho e^{-cx^2\sin^2\theta})-1}\,\dd\theta .}
 \label{eq:thetasum}
\end{equation}
The bracket in \eqref{eq:thetasum} denotes \emph{termwise umbral evaluation of the theta harmonics}, not substitution of a scalar for the nome. More explicitly, on the right it means first expanding \eqref{eq:theta} in harmonics, then evaluating \emph{each} Gaussian in the resulting series by \eqref{eq:umb0}. For real $x$ the evaluated factor is $J_0(2nx\sin\theta)$, whose modulus is at most one by its integral representation. The resulting series is uniformly absolutely convergent at every $\rho<1$, so integration and summation may be interchanged. The regulator also avoids the scalar nome $q=1$ at the endpoints prior to evaluation.

Equation \eqref{eq:thetasum} is important because it shows how an ordinary theta sum over quadratic exponents translates into a family of Bessel sums. The elementary operation of spectral weighting (multiplication by powers of the index) is then implemented by differentiation of the theta function. This supplies a compact formal language for creating further identities. It is not, however, an elementary evaluation of the unregulated Kapteyn series: expanding the entire theta function in powers of $c$ and interchanging all infinite sums is not justified by the preceding argument. In the following section we obtain the analytic value of $K_2$ by a different method and thereby justify passage to the limit $\rho\uparrow1$ in the regulated series.

\section{Quadratic summation by Parseval's identity}
\label{sec:parseval}
The Jacobian $g(u)$ of the Kepler map already encodes the Bessel amplitudes, by \eqref{eq:gfourier}. Its mean square must therefore contain the sum of their squared amplitudes. We can make this argument exact by Parseval's identity: if $F(u)=\sum_{n\in\mathbb Z}b_ne^{\ii nu}$ is square integrable on the circle, then
\begin{equation}
 \frac{1}{2\pi}\int_{-\pi}^{\pi}|F(u)|^2\,\dd u
 =\sum_{n\in\mathbb Z}|b_n|^2.
 \label{eq:parsevalid}
\end{equation}
Apply \eqref{eq:parsevalid} to $F=g$, whose coefficients are $b_n=J_n(nx)$ by \eqref{eq:coefficient}. Because $b_{-n}=b_n$ and $b_0=1$, the sum of squares is $1+2K_2(x)$. Also $g=1/h$ and $\dd u=h(\theta)\dd\theta$. Consequently, for $|x|<1$,
\begin{equation}
 \begin{aligned}
 1+2K_2(x)
 &=\frac{1}{2\pi}\int_{-\pi}^{\pi}g(u)^2\,\dd u\\
 &=\frac{1}{2\pi}\int_{-\pi}^{\pi}
       \frac{1}{[1-x\cos\theta]^2}(1-x\cos\theta)\,\dd\theta\\
 &=\frac{1}{2\pi}\int_{-\pi}^{\pi}\frac{\dd\theta}{1-x\cos\theta}.
 \end{aligned}
 \label{eq:parsevalcalc}
\end{equation}
To calculate the final integral, let $v=\tan(\theta/2)$. Then $\cos\theta=(1-v^2)/(1+v^2)$ and $\dd\theta=2\dd v/(1+v^2)$. As $\theta$ ranges from $-\pi$ to $\pi$, $v$ ranges over the real line. Thus the last integral in \eqref{eq:parsevalcalc} is
\begin{equation}
 \frac{1}{\pi}\int_{-\infty}^{\infty}
 \frac{\dd v}{(1-x)+(1+x)v^2}
 =\frac{1}{\sqrt{1-x^2}},
 \label{eq:tangent}
\end{equation}
where the result follows by setting $v=\sqrt{(1-x)/(1+x)}\,r$ and using $\int_{-\infty}^{\infty} (1+r^2)^{-1}\dd r=\pi$.
Hence we recover the classical identity
\begin{equation}
 \boxed{K_2(x)=\sum_{n\geq1}J_n^2(nx)
 =\frac12\left(\frac{1}{\sqrt{1-x^2}}-1\right),\qquad |x|<1.}
 \label{eq:K2}
\end{equation}
This demonstrates the convergence of $K_2(x)$ and justifies the Abel limit in \eqref{eq:thetasum} by monotone convergence of the nonnegative regulated coefficients. The theta representation and the Parseval method are complementary: the former encodes the algebraic structure of an entire class of sums, the latter supplies a direct analytic evaluation.

\subsection{Second-kind sums for generalized Bessel functions}

The argument needs only an invertible harmonic phase map and therefore extends naturally to the GBFs of Sec.~\ref{sec:multi}. Applying \eqref{eq:parsevalid} to \eqref{eq:gmult}, and changing the variable of integration with $\dd u=h\dd\theta$, we find
\begin{equation}
 1+2\sum_{n\geq1}\left[\Jg_n^{(\boldsymbol p)}(n\boldsymbol x)\right]^2
 =\frac{1}{2\pi}\int_{-\pi}^{\pi}
 \frac{\dd\theta}{1-\sum_j p_jx_j\cos(p_j\theta)}.
 \label{eq:GBF2}
\end{equation}
This is a quadratic companion to the first-kind theorem of \cite{dtlm}. It should be compared with \eqref{eq:mfirst}: the first-kind sum depends on the value of the Jacobian at the origin alone, whereas the second-kind sum probes its behavior throughout the circle.

For consecutive harmonics and two arguments let $h=1-x\cos\theta-2y\cos(2\theta)$. A closed form follows from an elementary algebraic factorization. To keep the expression real and unambiguous we first take $y>0$ and $|x|+2y<1$. Put $v=\cos\theta$ and
\begin{equation}
 h=1+2y-xv-4yv^2=4y(r_+-v)(v-r_-),\qquad
 r_\pm=\frac{-x\pm\sqrt{x^2+16y(1+2y)}}{8y}.
 \label{eq:roots}
\end{equation}
The positivity of $h$ for $-1\leq v\leq1$ implies $r_+>1$ and $r_-<-1$. Partial fractions \cite{ahlfors,gr} then yield
\begin{equation}
 \frac{1}{h}=
 \frac{1}{4y(r_+-r_-)}
 \left(\frac{1}{r_+-\cos\theta}
       +\frac{1}{\cos\theta-r_-}\right).
\end{equation}
Each term has a mean value of the kind evaluated in \eqref{eq:tangent}, with $a>1$ replacing $1$ in the constant term and $x=1$ in the cosine term. It follows that
\begin{equation}
 \boxed{
 \sum_{n\geq1}\Jg_n^2(nx,ny)=\frac12\left[
 \frac{1}{4y(r_+-r_-)}
 \left(\frac{1}{\sqrt{r_+^2-1}}+\frac{1}{\sqrt{r_-^2-1}}\right)-1\right].
 }
 \label{eq:tworad}
\end{equation}
This is a closed form analogous to \eqref{eq:K2}, not merely an integral representation. Other parameter chambers can be treated by the same integral with appropriate root branches. The case $y=0$ is obtained directly from \eqref{eq:GBF2} and reduces to \eqref{eq:K2}; if $x=0$ the sine is purely a second harmonic and the result is $\tfrac12[(1-4y^2)^{-1/2}-1]$, providing another check.

For three arguments, Eq.~\eqref{eq:GBF2} reads
\begin{equation}
 \sum_{n\geq1}\Jg_n^2(nx,ny,nz)=\frac12\left[
 \frac{1}{2\pi}\int_{-\pi}^{\pi}
 \frac{\dd\theta}{1-x\cos\theta-2y\cos2\theta-3z\cos3\theta}
 -1\right].
 \label{eq:threequad}
\end{equation}
Now the denominator as a polynomial of $v=\cos\theta$ is
\begin{equation}
 h(v)=1+2y+(9z-x)v-4yv^2-12zv^3 .
\end{equation}
For $z\neq0$ with simple roots $r_i$ (none on $[-1,1]$), partial fractions give $1/h(v)=\sum_i[h'(r_i)(v-r_i)]^{-1}$, where $h'$ in this formula is the derivative with respect to $v$. Let $B(r)=\sqrt{r^2-1}$ denote the analytic branch on $\mathbb C\setminus[-1,1]$ with $B(r)\sim r$ at infinity. The integral of $(r-\cos\theta)^{-1}$ is $1/B(r)$ after normalization by $2\pi$, initially for $r>1$ from \eqref{eq:tangent} and then by analytic continuation. Therefore
\begin{equation}
 \sum_{n\geq1}\Jg_n^2(nx,ny,nz)
 =\frac12\left[-\sum_{i=1}^{3}\frac{1}{h'(r_i)B(r_i)}-1\right].
 \label{eq:threeroot}
\end{equation}
The result is real because complex roots occur in conjugate pairs; repeated roots follow by continuous limits within the positivity domain. The integral \eqref{eq:threequad} remains valid even when this root decomposition is inconvenient. Thus the generalized second-kind sums can be reduced to the elementary Cauchy transform of the arcsine density $[\pi\sqrt{1-v^2}]^{-1}$ for any finite set of consecutive harmonics, with higher-degree polynomials in the denominator arising as more harmonics are included.

\subsection{Comparison of first- and second-kind sums}

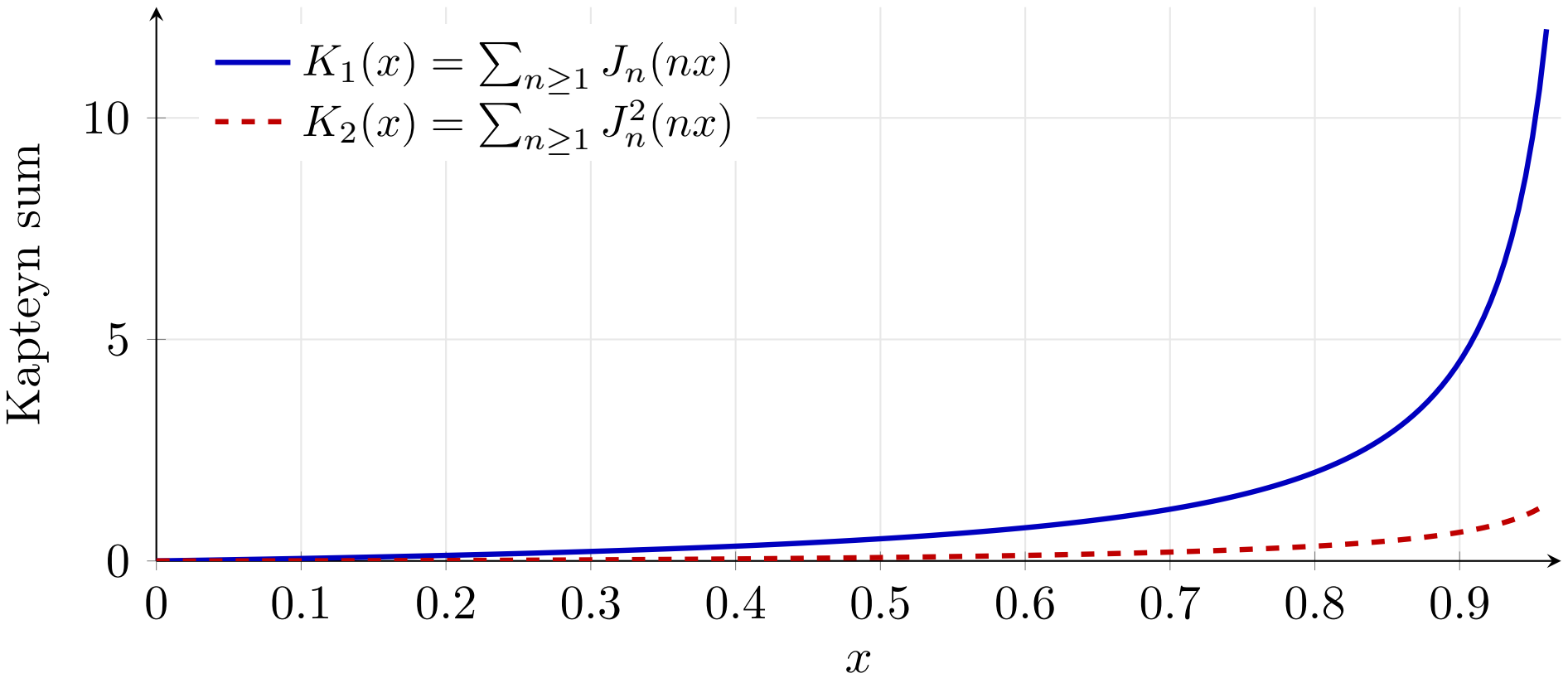
\begin{figure}[htbp]
\centering
\begin{tikzpicture}
\begin{axis}[width=.78\linewidth,height=6.0cm,axis lines=left,xmin=0,xmax=.97,ymin=0,ymax=12.5,
xlabel={$x$},ylabel={Kapteyn sum},grid=major,grid style={gray!18},legend pos=north west,
legend style={draw=none,fill=white,font=\small},samples=200,domain=0:.96]
\addplot[blue!75!black,very thick]{x/(2*(1-x))};\addlegendentry{$K_1(x)=\sum_{n\geq1}J_n(nx)$}
\addplot[red!75!black,very thick,dashed]{0.5*(1/sqrt(1-x^2)-1)};\addlegendentry{$K_2(x)=\sum_{n\geq1}J_n^2(nx)$}
\end{axis}
\end{tikzpicture}
\caption{First-kind (amplitude) and second-kind (quadratic) Kapteyn sums for $0\leq x\leq0.96$, calculated from Eqs.~\eqref{eq:K1} and \eqref{eq:K2}. The first-kind pole and the second-kind square-root singularity have distinct origins in the same Jacobian.}
\label{fig:compare}
\end{figure}

The two types of scalar sum are compared in Fig.~\ref{fig:compare}. For small eccentricity, $K_1(x)=x/2+O(x^2)$ while $K_2(x)=x^2/4+O(x^4)$: this is consistent with the leading term $J_1(x)\simeq x/2$. For positive $x$ approaching unity the leading divergent terms are
\begin{equation}
 K_1(x)\sim\frac{1}{2(1-x)},\qquad
 K_2(x)\sim\frac{1}{2\sqrt{2(1-x)}} .
 \label{eq:asympt}
\end{equation}
The first kind probes the point of greatest angular stretching for positive $x$, whereas the second kind involves an angular average of that singular Jacobian. This accounts for the milder divergence of the quadratic sum. Neither formula is to be extended across $x=1$ using the present inverse-map argument, because strict invertibility with a bounded smooth inverse Jacobian fails there.

The comparison reinforces the lesson of the preceding discussion: the nature of the sum determines whether a point evaluation or an integral functional of the underlying phase map is appropriate. The next development exploits a further functional, namely the mean square of the differentiated Jacobian.

\section{Weighted second-kind series}
\label{sec:weighted}

Weighted sums arise when moments of a harmonic spectrum are requested. For example, multiplying the squared amplitude of its $n$th harmonic by $n^2$ measures the spectral analogue of a derivative norm. The theta correspondence and the Parseval representation both supply mechanisms for computing these quantities.

For a nonnegative integer $p$, the operator $(-\partial_\phi^2/4)^p$ acting on $\vartheta_3(\phi,q)$ multiplies its Fourier coefficient by $n^{2p}$. It is essential that the derivative act on the first argument with the nome held fixed; only thereafter is the formal nome substituted. Explicitly, with the same interpretation of the bracket as in \eqref{eq:thetasum}, for $p\geq1$,
\begin{equation}
 \sum_{n\geq1}\rho^{n^2}n^{2p}J_n^2(nx)=\frac{1}{2\pi}\int_0^\pi
 \ev{\left.
   \left(-\tfrac14\partial_\phi^2\right)^p\vartheta_3(\phi,q)
   \right|_{\phi=\theta,\ q=\rho e^{-cx^2\sin^2\theta}}}\dd\theta .
 \label{eq:weightedtheta}
\end{equation}
Differentiating after setting $\phi=\theta$ and $q=q(\theta)$ would introduce extra derivative terms and would not give the desired weights. For $\rho<1$ the same absolute convergence argument applies because $n^{2p}\rho^{n^2}$ is summable.

An independent analytic construction follows by differentiating the smooth Fourier series \eqref{eq:gfourier} $p$ times with respect to $u$. Its $n$th Fourier coefficient is $(\ii n)^pJ_n(nx)$; its zero coefficient is zero if $p\geq1$. Parseval thus gives
\begin{equation}
 \boxed{2\sum_{n\geq1}n^{2p}J_n^2(nx)
 =\frac{1}{2\pi}\int_{-\pi}^{\pi}|g^{(p)}(u)|^2\dd u
 =\frac{1}{2\pi}\int_{-\pi}^{\pi}
 h(\theta)\left|\left(h^{-1}\partial_\theta\right)^p h^{-1}\right|^2\dd\theta.}
 \label{eq:parsevalp}
\end{equation}
The last equality makes explicit the chain rule $\partial_u=h^{-1}\partial_\theta$. For $h>0$ all derivatives are bounded and the Fourier series is rapidly decreasing; hence the unregulated weighted sums converge for every fixed $p$. It is also clear from this formula that the generalized map \eqref{eq:multimap} admits the same prescription with ordinary Bessel coefficients replaced by GBFs.

\subsection{The explicit $n^2$ sum and Cauchy's integral formula}
At $p=1$ and $h=1-x\cos\theta$,
\begin{equation}
 g'(u)=\frac{1}{h}\frac{\dd}{\dd\theta}\frac{1}{h}
 =-\frac{x\sin\theta}{(1-x\cos\theta)^3}.
\end{equation}
From \eqref{eq:parsevalp} we therefore obtain
\begin{equation}
 W_2(x)\equiv\sum_{n\geq1}n^2J_n^2(nx)
 =\frac{x^2}{4\pi}\int_{-\pi}^{\pi}
 \frac{\sin^2\theta}{(1-x\cos\theta)^5}\dd\theta .
 \label{eq:Wint}
\end{equation}
We now evaluate the right-hand side using Cauchy's integral formula \cite{ahlfors}, which proves useful for higher derivatives as well (see also the standard angular integrals in \cite{gr}). Introduce the family of angular moments
\begin{equation}
 I_k(a,x)=\frac{1}{2\pi}\int_{-\pi}^{\pi}
 \frac{\dd\theta}{(a-x\cos\theta)^k},\qquad a>|x|,\ k\geq1 .
 \label{eq:Ik}
\end{equation}
With $z=e^{\ii\theta}$, $\cos\theta=(z+z^{-1})/2$, and the unit circle oriented counterclockwise, we have for $x\neq0$
\begin{equation}
 I_1(a,x)=\frac{1}{2\pi\ii}\oint_{|z|=1}
 \frac{\dd z}{az-\frac{x}{2}(z^2+1)}
 =-\frac{2}{x}\frac{1}{2\pi\ii}\oint_{|z|=1}
 \frac{\dd z}{(z-r_-)(z-r_+)},
 \label{eq:contour}
\end{equation}
where $r_\pm=(a\pm\sqrt{a^2-x^2})/x$. Only $r_-$ is inside the unit circle. Applying Cauchy's formula to the analytic factor $(z-r_+)^{-1}$ gives
\begin{equation}
 I_1(a,x)=-\frac{2}{x(r_--r_+)}=\frac{1}{\sqrt{a^2-x^2}}.
\end{equation}
The limit $x=0$ is immediate. Differentiating $k-1$ times under the integral sign is legitimate for $a>|x|$ (the denominator is bounded away from zero), and
\begin{equation}
 I_k(a,x)=\frac{(-1)^{k-1}}{(k-1)!}
 \partial_a^{k-1}\frac{1}{\sqrt{a^2-x^2}}.
 \label{eq:Idiff}
\end{equation}
Equivalently this follows by applying the higher-order Cauchy integral formula with respect to the parameter $a$ in a small circle within the domain of analyticity. For $k=3,4,5$ the derivatives give
\begin{align}
 I_3(a,x)&=\frac{2a^2+x^2}{2(a^2-x^2)^{5/2}},\\
 I_4(a,x)&=\frac{a(2a^2+3x^2)}{2(a^2-x^2)^{7/2}},\\
 I_5(a,x)&=\frac{8a^4+24a^2x^2+3x^4}{8(a^2-x^2)^{9/2}}.
 \label{eq:I5}
\end{align}
To use these in \eqref{eq:Wint}, observe the simple identity
$x^2\sin^2\theta=x^2-(1-h)^2=x^2-1+2h-h^2$.
Thus
\begin{equation}
 W_2(x)=\frac12\big[(x^2-1)I_5(1,x)+2I_4(1,x)-I_3(1,x)\big].
\end{equation}
Set $d=1-x^2$ and substitute the explicit moments. Combining over the common denominator gives
\begin{equation}
 W_2(x)=\frac{-(8+24x^2+3x^4)+8(2+3x^2)-4(2+x^2)d}
 {16d^{7/2}}
 =\frac{x^2(4+x^2)}{16(1-x^2)^{7/2}}.
\end{equation}
Our final closed form is therefore
\begin{equation}
 \boxed{\sum_{n\geq1}n^2J_n^2(nx)
 =\frac{x^2(4+x^2)}{16(1-x^2)^{7/2}},\qquad |x|<1.}
 \label{eq:Wclosed}
\end{equation}
The leading small-$x$ term is $x^2/4$ as expected from the $n=1$ contribution; near $x=1$ the stronger divergence reflects the concentration of higher harmonics. Formula \eqref{eq:Idiff} also provides an algebraic algorithm for the integrals obtained from higher values of $p$ in \eqref{eq:parsevalp}.

\section{An umbral derivation of the Lerche--Newberger sum}
\label{sec:newberger}

A further class of fixed-argument series contains a denominator linear in the harmonic index. It arises in the response of charged particles in a magnetic field and differs from the Kapteyn sums in that the harmonic argument does not grow with the index. The equal-argument theorem was obtained by Lerche in 1966 \cite{lerche66} and subsequently generalized by Newberger \cite{newberger}; see also the historical discussion in \cite{lerchecomment} and the generalized formulation in \cite{kwh}. In Sec.~4 of the investigation of 1989 \cite[Eqs.~(40)--(56)]{dgrt}, it was related to Anger functions and to the generating function of Bessel products. We shall recover the equal-argument theorem and the unequal-argument integral by an umbral method, exploiting precisely the same Gaussian image and Vandermonde convolution as in Sec.~\ref{sec:umbral} and the addition theorem. The objective here is not a new identity for the classical sum, but a common constructive derivation and a prescription for related resonant sums. We restrict the proof to integer harmonic orders on the left; convergence conditions for more general orders and denominators must be treated separately \cite{bakker}.

\subsection{The harmonic resolvent and the mixed-argument kernel}
Let $\mu\in\mathbb C\setminus\mathbb Z$ and $x,y$ be real. Define
\begin{equation}
 \mathcal S_\mu(x,y)=\sum_{n\in\mathbb Z}
 \frac{J_n(x)J_n(y)}{n+\mu},\qquad
 \mathcal S_\mu(x)=\mathcal S_\mu(x,x).
 \label{eq:newdef}
\end{equation}
The Bessel coefficients decay factorially with $|n|$ on compact argument sets, and the sum is locally uniformly convergent away from integer $\mu$. The denominator has the elementary integral representation
\begin{equation}
 \frac{1}{n+\mu}=\frac{(-1)^n}{2\sin(\pi\mu)}
 \int_{-\pi}^{\pi}e^{\ii(n+\mu)\phi}\,\dd\phi .
 \label{eq:reskernel}
\end{equation}
Inserting \eqref{eq:reskernel} into \eqref{eq:newdef}, we can sum before integrating by absolute convergence. The factor $(-1)^n=e^{\ii n\pi}$ shifts the angle of the addition theorem \eqref{eq:add} by $\pi$. Consequently
\begin{align}
 \mathcal S_\mu(x,y)
 &=\frac{1}{2\sin(\pi\mu)}
 \int_{-\pi}^{\pi} e^{\ii\mu\phi}
 J_0\!\left(\sqrt{x^2+y^2+2xy\cos\phi}\right)\dd\phi \notag\\
 &=\frac{1}{\sin(\pi\mu)}\int_0^\pi \cos(\mu\phi)
 \ev{\exp\!\left[-\frac{c}{4}(x^2+y^2+2xy\cos\phi)\right]}\dd\phi .
 \label{eq:mixedumb}
\end{align}
This gives the integral previously obtained in \cite[Eq.~(56)]{dgrt} by a different route, and is already an umbral summation formula for unequal arguments. Since the moment expansion is absolutely and uniformly convergent on the compact integration interval, the bracket can be evaluated coefficient by coefficient after integration. The square root is immaterial in the Gaussian representation. In general the answer for $x\ne y$ is not a single product of opposite-order Bessel functions; for example $y=0$ gives $J_0(x)/\mu$.

Equivalently, if $\mathcal N=-\ii\partial_\phi$ is the harmonic-number operator and
$F(\phi)=\sum_n J_n(x)J_n(y)e^{\ii n\phi}$, then the sum is
\begin{equation}
 \mathcal S_\mu(x,y)=\left[(\mu+\mathcal N)^{-1}F(\phi)\right]_{\phi=0}.
 \label{eq:newresolvent}
\end{equation}
Here the inverse is defined on Fourier modes and \eqref{eq:reskernel} realizes its value at the origin. This is the circle analogue of the operational resolvent in Sec.~\ref{sec:fixed}; the operator is now diagonal in the harmonic basis rather than an order-raising derivative.

\subsection{The equal-argument case: gamma moments and Vandermonde convolution}
\label{sec:newmoment}
With $y=x>0$ the Gaussian in \eqref{eq:mixedumb} takes the form $\exp[-cx^2\cos^2(\phi/2)]$. Expanding it before evaluation gives
\begin{equation}
 \mathcal S_\mu(x)=\frac{1}{\sin(\pi\mu)}
 \sum_{k=0}^\infty\frac{(-x^2)^k}{(k!)^2}\,A_k(\mu),
 \qquad
 A_k(\mu)=\int_0^\pi\cos(\mu\phi)\cos^{2k}(\phi/2)\,\dd\phi .
 \label{eq:newseries}
\end{equation}
One factorial comes from the exponential and the other from $\ev{c^k}=1/k!$. The remaining integral can be evaluated without any Bessel product formula. Indeed, writing $f_k(\phi)=\cos^{2k}(\phi/2)$,
\begin{equation}
 f_k''=\frac{k(2k-1)}{2}f_{k-1}-k^2f_k\qquad (k\geq1).
\end{equation}
Two integrations by parts yield $\int_0^\pi f_k''\cos(\mu\phi)\,\dd\phi=-\mu^2A_k(\mu)$; the boundary terms vanish for $k\geq1$. Thus
\begin{equation}
 (k^2-\mu^2)A_k(\mu)=\frac{k(2k-1)}2 A_{k-1}(\mu),
 \qquad A_0(\mu)=\frac{\sin(\pi\mu)}{\mu}.
 \label{eq:newmomrec}
\end{equation}
Iteration, together with the gamma reflection formula, yields
\begin{equation}
 A_k(\mu)=\frac{\pi(2k)!}{4^k\Gamma(k+1+\mu)\Gamma(k+1-\mu)} .
 \label{eq:newmom}
\end{equation}
The result extends at integer $\mu$ by continuity for the moments themselves, although the resolvent may have a pole. Substitution of \eqref{eq:newmom} into \eqref{eq:newseries} gives
\begin{equation}
 \mathcal S_\mu(x)=\frac{\pi}{\sin(\pi\mu)}
 \sum_{k=0}^{\infty}
 \frac{(-x^2/4)^k(2k)!}
 {(k!)^2\Gamma(k+1+\mu)\Gamma(k+1-\mu)} .
 \label{eq:newgamm}
\end{equation}

It remains to identify the series. Introduce two \emph{independent} umbral symbols with moments
$\ev{c^a d^b}=1/[\Gamma(1+a)\Gamma(1+b)]$. Setting $w=x^2/4$ in \eqref{eq:umb} yields
\begin{equation}
 J_\mu(x)J_{-\mu}(x)
 =\ev{c^\mu d^{-\mu} e^{-w(c+d)}}
 =\sum_{k\geq0}(-w)^k
 \sum_{j=0}^k
 \frac{1}{j!(k-j)!\Gamma(1+\mu+j)\Gamma(1-\mu+k-j)} .
 \label{eq:newproduct}
\end{equation}
The generalized Vandermonde convolution (valid for complex upper parameters and nonnegative integral lower parameters) gives
\begin{align}
 &\sum_{j=0}^k\binom{k+\mu}{k-j}\binom{k-\mu}{j}
 =\binom{2k}{k},\\
 &\sum_{j=0}^k
 \frac{1}{j!(k-j)!\Gamma(1+\mu+j)\Gamma(1-\mu+k-j)}
 =\frac{(2k)!}{(k!)^2\Gamma(k+1+\mu)\Gamma(k+1-\mu)}.
 \label{eq:newvand}
\end{align}
The first equality follows from the coefficient of $t^k$ in $(1+t)^{k+\mu}(1+t)^{k-\mu}$; the second follows by dividing by the two upper gamma factors (with removable exceptional cases understood by analytic continuation). The expression in \eqref{eq:newproduct} coincides term by term with the series in \eqref{eq:newgamm}. We therefore obtain
\begin{equation}
 \boxed{\displaystyle
 \sum_{n=-\infty}^{\infty}\frac{J_n^2(x)}{n+\mu}
 =\frac{\pi}{\sin(\pi\mu)}J_\mu(x)J_{-\mu}(x),
 \qquad \mu\notin\mathbb Z .}
 \label{eq:newberger}
\end{equation}
The proof has identified the two independently evaluated symbols in the Bessel product by a finite convolution, not by treating the umbral evaluation as multiplicative. Formula \eqref{eq:newberger} is regular at $x=0$ by taking the limit of the product ($\mathcal S_\mu(0)=1/\mu$), is even in $x$ for real $x$ with consistent branches, and is odd in $\mu$ by symmetry of the squared integer-order coefficients. At $\mu=m\in\mathbb Z$ the residue is $J_{-m}^2(x)=J_m^2(x)$ (the pole may be removable when this coefficient vanishes), as is also seen from the sine factor and the integer-order reflection property of the Bessel functions. These simple checks fix both the normalization and the sign.

An instructive example is $\mu=1/2$. Using the elementary half-integer Bessel functions,
$J_{1/2}(x)=\sqrt{2/(\pi x)}\sin x$ and $J_{-1/2}(x)=\sqrt{2/(\pi x)}\cos x$, we find
\begin{equation}
 \sum_{n\in\mathbb Z}\frac{J_n^2(x)}{n+1/2}=\frac{\sin(2x)}{x}.
 \label{eq:newhalf}
\end{equation}
This reduces to 2 at $x=0$.

\subsection{Other resolvent sums and the plasma-physics interpretation}
\label{sec:plasma}
In a uniform magnetic field a particle's cyclotron motion produces harmonics with signed Larmor argument $x=k_\perp v_\perp/\Omega$, where $\Omega$ is the signed cyclotron frequency and $k_\perp$ the magnitude of the perpendicular wave vector. The linear response in the usual Fourier convention $e^{\ii(\boldsymbol k\cdot\boldsymbol r-\omega t)}$ contains denominators $\omega-k_\parallel v_\parallel-n\Omega$ \cite{newberger,stix}. With $\mu=(k_\parallel v_\parallel-\omega)/\Omega$,
\begin{equation}
 \sum_n\frac{J_n^2(x)}{\omega-k_\parallel v_\parallel-n\Omega}
 =-\frac{1}{\Omega}\mathcal S_\mu(x).
 \label{eq:plasmares}
\end{equation}
This is a scalar harmonic sum at fixed particle velocity, not by itself a complete dielectric tensor. A direct kinetic-orbit formulation avoiding the introduction of the infinite harmonic sums in the first place is discussed by Qin, Phillips and Davidson \cite{qin}. Ricci developed this orbit formulation in terms of incomplete-Bessel functions for the linear susceptibility tensor \cite{ricciLinear} and extended it to the first nonlinear Vlasov--Maxwell response using bivariate kernels \cite{ricciNonlinear}. The complex-frequency prescription of the physical response must be retained when approaching real resonances.

Other combinations that enter response coefficients follow without a separate inversion. By polynomial division and \eqref{eq:neumann2}, together with $\sum_n nJ_n^2(x)=0$,
\begin{align}
 \sum_n\frac{nJ_n^2(x)}{n+\mu}&=1-\mu\mathcal S_\mu(x),\\
 \sum_n\frac{n^2J_n^2(x)}{n+\mu}&=-\mu+\mu^2\mathcal S_\mu(x),\\
 \sum_n\frac{J_n(x)J_n'(x)}{n+\mu}&=\frac12\partial_x\mathcal S_\mu(x),\\
 \sum_n\frac{J_n^2(x)}{(n+\mu)^2}&=-\partial_\mu\mathcal S_\mu(x).
 \label{eq:newweights}
\end{align}
All derivatives are justified by local uniform convergence off the poles. Higher powers of $n$ are handled by polynomial division and differentiation of \eqref{eq:equaladd} at zero angle, and higher powers of the denominator by further derivatives with respect to $\mu$.

It is worth recalling the companion Anger identity from \cite[Eq.~(48)]{dgrt}. The same Fourier kernel \eqref{eq:reskernel}, applied now to $\sum_n J_n(x)e^{\ii n\phi}=e^{\ii x\sin\phi}$ rather than to the product, gives
\begin{equation}
 \sum_{n\in\mathbb Z}\frac{J_n(x)}{n+\mu}
 =\frac{\pi}{\sin(\pi\mu)}\mathsf{J}_\mu(x),
 \qquad
 \mathsf{J}_\mu(x)=\frac{1}{\pi}\int_0^\pi
 \cos(\mu\phi-x\sin\phi)\,\dd\phi .
 \label{eq:anger}
\end{equation}
For nonintegral $\mu$ the Anger function $\mathsf{J}_\mu$ is distinct from $J_\mu$. Equation \eqref{eq:anger} illustrates why simply replacing the order by a nonintegral spectral parameter is insufficient in a general fixed-argument sum.

The sums in \eqref{eq:newberger} and \eqref{eq:anger} follow from a single function of the gyrophase. With the harmonic-number operator $\mathcal N=-\ii\partial_\phi$ as in \eqref{eq:newresolvent}, put $R_\mu=(\mu+\mathcal N)^{-1}$ and define $U_x$ as multiplication by $e^{\ii x\sin\phi}$. For $\mu\notin\mathbb Z$, the incomplete-Bessel function introduced in \cite[Eqs.~(4), (10a) and (16)]{ricciLinear} has the representation
\begin{equation}
 G_\mu(x,\psi)=(R_\mu U_x1)(-\psi)
 =\sum_{n\in\mathbb Z}\frac{J_n(x)e^{-\ii n\psi}}{n+\mu}.
 \label{eq:incomplete}
\end{equation}
Here $1$ denotes the constant function and $-\psi$ accounts for the Fourier convention in \eqref{eq:newresolvent}. Evaluation at $\psi=0$ gives the sum in \eqref{eq:anger}. By Fourier orthogonality we also have
\begin{equation}
 \frac{1}{2\pi}\int_0^{2\pi}e^{\ii x\sin\psi}G_\mu(y,\psi)\,\dd\psi
 =\sum_{n\in\mathbb Z}\frac{J_n(x)J_n(y)}{n+\mu}
 =\mathcal S_\mu(x,y).
 \label{eq:incompleteprojection}
\end{equation}
For $y=x$ this is the angular integral $I_{0,0}$ of \cite[Eqs.~(82)--(83)]{ricciLinear}, evaluated here by the gamma moments and finite convolution of Sec.~\ref{sec:newmoment}. This provides a direct operational bridge between the incomplete-Bessel orbit formulation and the classical harmonic sum.

\subsection{Maxwellian average and modified Bessel functions}
\label{sec:maxwell}
For a nonrelativistic Maxwellian isotropic in the perpendicular velocity plane, put
$t=v_\perp^2/(2v_T^2)$, with $v_T=\sqrt{T/m}$ ($T$ in energy units), and let
$b=k_\perp^2v_T^2/\Omega^2$. The normalized perpendicular average has measure $e^{-t}\dd t$ and $x^2=2bt$. Since the squared Bessel functions are insensitive to the sign of their argument, the usual thermal harmonic factor \cite{stix} is
\begin{equation}
 \Gamma_n(b)=\int_0^\infty e^{-t}J_n^2(\sqrt{2bt})\,\dd t
 =e^{-b}I_n(b).
 \label{eq:maxwell}
\end{equation}
The umbral proof follows by averaging \eqref{eq:add} at equal arguments. The average of its Gaussian image is
\begin{align}
 \int_0^\infty e^{-t}\ev{e^{-c b t(1-\cos\phi)}}\dd t
 &=\sum_{k\geq0}\frac{[-b(1-\cos\phi)]^k}{(k!)^2}
 \int_0^\infty e^{-t}t^k\dd t\notag\\
 &=e^{-b(1-\cos\phi)}.
 \label{eq:thermalumb}
\end{align}
The termwise integral is absolutely justified for finite real $b$ because the sum of absolute integrated coefficients is $e^{b(1-\cos\phi)}$. Fourier comparison with the modified Bessel generating function yields \eqref{eq:maxwell}. Thus the Laplace operation cancels one reciprocal-gamma moment of the umbral Gaussian and converts the Bessel kernel into an ordinary exponential. Applying the harmonic resolvent to this exponential gives a related sum rule directly relevant to hot-plasma response:
\begin{equation}
 \boxed{\displaystyle
 \sum_{n\in\mathbb Z}\frac{e^{-b}I_n(b)}{n+\mu}
 =\frac{e^{-b}}{\sin(\pi\mu)}
 \int_0^\pi e^{-b\cos\phi}\cos(\mu\phi)\,\dd\phi .}
 \label{eq:thermalnew}
\end{equation}
It is also the perpendicular average of \eqref{eq:newberger}. Indeed for $b\geq0$, $\sum_n J_n^2(x)=1$, so for $\mu$ off the integers the interchange of averaging and summation is dominated by $\sup_n|n+\mu|^{-1}$. The $b=0$ limit is $1/\mu$, and the residue at $\mu=m$ is $e^{-b}I_m(b)$. Two useful checks are
\begin{equation}
 \sum_n\Gamma_n(b)=1,\qquad
 \sum_n n^2\Gamma_n(b)=b,
 \label{eq:thermom}
\end{equation}
which follow from the value and second angular derivative of $e^{-b(1-\cos\phi)}$ at zero. The remaining parallel velocity integration of a kinetic response generally requires the usual plasma dispersion function with the appropriate causal contour; \eqref{eq:thermalnew} does not remove that step.

\subsection{A generalized harmonic kernel}
The circle resolvent also applies to the generalized Bessel coefficients of Sec.~\ref{sec:multi}. If $P(\theta)=\sum_j x_j\sin(p_j\theta)$ with real parameters and $a_n=\Jg_n^{(\boldsymbol p)}(\boldsymbol x)$, introduce the autocorrelation
\begin{align}
 C(\phi)&=\sum_n|a_n|^2 e^{\ii n\phi}\notag\\
 &=\frac{1}{2\pi}\int_{-\pi}^{\pi}
 \exp\!\left[2\ii\sum_j x_j\cos(p_j\theta)\sin(p_j\phi/2)\right]\dd\theta .
 \label{eq:gbfcorr}
\end{align}
This follows by multiplying $e^{\ii P(\theta+\phi/2)}$ and the conjugate of $e^{\ii P(\theta-\phi/2)}$ and integrating out the common angle. Equation \eqref{eq:reskernel} then supplies
\begin{equation}
 \sum_n\frac{|a_n|^2}{n+\mu}
 =\frac{1}{2\sin(\pi\mu)}
 \int_{-\pi}^{\pi}e^{\ii\mu\phi}C(\phi+\pi)\,\dd\phi .
 \label{eq:gbfnew}
\end{equation}
For a single fundamental harmonic this gives \eqref{eq:mixedumb} at equal arguments. For several harmonics $|a_{-n}|^2$ need not equal $|a_n|^2$, so the full complex kernel must be used. The result is a convergent integral formula (smooth periodic phase gives rapid Fourier decay), not a claim that the right-hand side of \eqref{eq:newberger} can be generalized by a formal replacement of $J_{\pm\mu}$. In fact, generalized functions of fractional order require a separate definition, and the generalized Lerche--Newberger analysis of \cite{kwh} makes use of generalized Anger functions. The present correlation formula indicates how the fixed-argument Bessel sum rules can be connected to the multiharmonic framework of this article while respecting this distinction.

\subsection{Successive harmonic resolvents}
\label{sec:successive}
In \eqref{eq:gbfnew} several harmonics enter a single phase. In the first nonlinear plasma response a second orbit integration acts on the result of the first \cite[Secs.~5 and 7]{ricciNonlinear}. In the basis $e_n(\phi)=e^{\ii n\phi}$, for real $x$ and $\eta\in\mathbb C\setminus\mathbb Z$, put
\begin{equation}
 R_x(\eta)=U_x^{-1}R_\eta U_x
          =(\eta+\mathcal N+x\cos\phi)^{-1}.
 \label{eq:conjres}
\end{equation}
The second equality follows from $U_x^{-1}\mathcal N U_x=\mathcal N+x\cos\phi$. The harmonic-number operator is self-adjoint on the periodic Sobolev domain $H^1$ in $L^2([0,2\pi],\dd\phi/(2\pi))$ and has spectrum $\mathbb Z$; $U_x$ is unitary for real $x$. Thus the resolvent is bounded off the integer spectrum. Its matrix elements are
\begin{equation}
 [R_x(\eta)]_{mn}=\langle e_m,R_x(\eta)e_n\rangle_{L^2}
 =\frac{1}{2\pi}\int_0^{2\pi}e^{-\ii m\phi}
 (R_x(\eta)e_n)(\phi)\,\dd\phi .
 \label{eq:resmatrix}
\end{equation}
In particular, since $e_0=1$, the Jacobi--Anger expansion gives
\begin{equation}
 \begin{aligned}
 [R_x(\eta)]_{00}
 &=\frac{1}{2\pi}\int_0^{2\pi}e^{-\ii x\sin\phi}
       \sum_{n\in\mathbb Z}\frac{J_n(x)e^{\ii n\phi}}{\eta+n}\,\dd\phi\\
 &=\sum_{n\in\mathbb Z}\frac{J_n^2(x)}{\eta+n}
 =\mathcal S_\eta(x).
 \end{aligned}
 \label{eq:res00}
\end{equation}
Thus the Lerche--Newberger sum is precisely the zeroth diagonal matrix element of the conjugated harmonic resolvent. More generally, replacing $U_x$ by multiplication by $e^{\ii P(\phi)}=\sum_j a_j e^{\ii j\phi}$ gives, by Fourier orthogonality, the generalized sum $\sum_j|a_j|^2/(j+\eta)$ of \eqref{eq:gbfnew} as the zeroth diagonal matrix element.

For the sinusoidal phase, the Jacobi--Anger expansion gives $U_x e_n=\sum_j J_{j-n}(x)e_j$. Since $U_x$ is unitary, we obtain the shifted sums of \cite[Appendix B, Eqs.~(B13)--(B14)]{ricciLinear},
\begin{equation}
 \begin{aligned}
 [R_x(\eta)]_{mn}
 &=\langle U_xe_m,R_\eta U_xe_n\rangle_{L^2}
 =\sum_{j\in\mathbb Z}\frac{J_{j-m}(x)J_{j-n}(x)}{j+\eta}\\
 &=T_{m-n}(x,\eta+n),
 \end{aligned}
 \label{eq:turkin}
\end{equation}
where the last equality follows by shifting the index, and $T_\ell(x,\eta)=[R_x(\eta)]_{\ell0}$ is Turkin's function. Its connection with the incomplete-Bessel function introduced in Sec.~\ref{sec:plasma} follows directly from the Jacobi--Anger expansion,
\begin{equation}
 e^{\ii x\sin\psi}G_\eta(x,\psi)
 =\sum_{\ell\in\mathbb Z}T_\ell(x,\eta)e^{-\ii\ell\psi}.
 \label{eq:turkinG}
\end{equation}
Thus Turkin's functions are precisely the Fourier coefficients of the gyrophase-dependent factor resulting from the first orbit integration and entering the second. Since $J_j(-x)=(-1)^jJ_j(x)$, we have $T_\ell(-x,\eta)=(-1)^\ell T_\ell(x,\eta)$. Hence the sign of the Larmor argument $k_\perp v_\perp/\Omega$, immaterial for the scalar sum in \eqref{eq:plasmares}, must be retained for odd shifted harmonics at fixed gyrophase.

Let $\psi_k=\varphi-\varphi_k$ and $\psi_q=\varphi-\varphi_q$ denote the outer and inner gyrophases, respectively. In accordance with the angular projection in \cite[Eq.~(10.6)]{ricciNonlinear}, we adopt the relative-angle convention
\begin{equation}
 \Delta=\psi_k-\psi_q=\varphi_q-\varphi_k .
 \label{eq:relativephase}
\end{equation}
Writing $\psi_k=\psi$, the inner gyrophase is therefore $\psi_q=\psi-\Delta$. Their relative displacement is accounted for by the translation operator
\begin{equation}
 (D_\Delta f)(\phi)=f(\phi+\Delta),\qquad
 D_\Delta e_n=e^{\ii n\Delta}e_n ,
 \label{eq:rotation}
\end{equation}
where the sign of the translation follows from the Fourier convention $\phi=-\psi$ adopted in Sec.~\ref{sec:plasma}.

The two successive orbit integrations can now be represented by the composition of two harmonic resolvents, with the translation operator acting between them. More precisely, for $\mu,\nu\in\mathbb C\setminus\mathbb Z$ and $p,r,a\in\mathbb Z$, the projected bivariate kernel introduced in \cite[Eqs.~(10.6) and (10.11)]{ricciNonlinear} admits the representation
\begin{equation}
 K_p^{(r,a)}(x,y,\Delta;\mu,\nu)
 =[R_x(\mu+a-r)D_\Delta R_y(\nu+a)]_{p,-a}.
 \label{eq:bivoperator}
\end{equation}
Indeed, inserting the Fourier resolution of the identity between the two resolvents and using the matrix elements derived above gives
\begin{align}
 K_p^{(r,a)}(x,y,\Delta;\mu,\nu)
 &=\sum_{n\in\mathbb Z}[R_x(\mu+a-r)]_{pn}
       e^{\ii n\Delta}[R_y(\nu+a)]_{n,-a}\notag\\
 &=\sum_{n\in\mathbb Z}e^{\ii n\Delta}
 T_{p-n}(x,\mu+n+a-r)T_{n+a}(y,\nu).
 \label{eq:bivseries}
\end{align}
Thus the harmonic convolution appearing in the nonlinear response arises naturally from the composition of the two resolvents. The intermediate harmonic $n$ carries the result of the inner integration into the outer one. The series converges absolutely by the Cauchy--Schwarz inequality, since both resolvents are bounded and their matrix rows and columns are therefore square summable.

A particularly simple reduction occurs when $y=x$ and $\Delta=0$. In this case both factors are resolvents of the same operator $\mathcal N+x\cos\phi$, and the standard resolvent identity
\begin{equation}
 R_x(\alpha)R_x(\beta)=\frac{R_x(\alpha)-R_x(\beta)}{\beta-\alpha}
 \label{eq:residentity}
\end{equation}
applies for $\alpha\ne\beta$. Taking $\alpha=\mu+a-r$ and $\beta=\nu+a$ and extracting the $(p,-a)$ matrix element, we obtain
\begin{equation}
 K_p^{(r,a)}(x,x,0;\mu,\nu)
 =\frac{T_{p+a}(x,\mu-r)-T_{p+a}(x,\nu)}{\nu-\mu+r}.
 \label{eq:divdiff}
\end{equation}
The bivariate kernel thus reduces to a divided difference of Turkin's function. In the limit $\nu\to\mu-r$ this becomes
\begin{equation}
 K_p^{(r,a)}(x,x,0;\mu,\mu-r)
 =-\left.\partial_\eta T_{p+a}(x,\eta)\right|_{\eta=\mu-r}.
 \label{eq:divdifflimit}
\end{equation}
In particular, the scalar projection gives
\begin{equation}
 K_0^{(0,0)}(x,x,0;\mu,\mu)=-\partial_\mu\mathcal S_\mu(x)
 =\sum_{n\in\mathbb Z}\frac{J_n^2(x)}{(n+\mu)^2},
 \label{eq:sqden}
\end{equation}
recovering precisely the harmonic sum in \eqref{eq:newweights} before velocity integration.

\paragraph{An addition formula for the projected kernel.}
For distinct Larmor phases the preceding reduction is generally unavailable. The common angular dependence of the two orbit integrations can nevertheless be combined by an addition theorem, leading to a Gaussian representation involving a single umbral symbol.

Translating the integration interval in \eqref{eq:reskernel} from $[-\pi,\pi]$ to $[0,2\pi]$, we have
\begin{equation}
 \frac{1}{n+\eta}=\int_0^{2\pi}q_\eta(u)e^{\ii nu}\,\dd u,
 \qquad q_\eta(u)=\frac{e^{\ii\eta(u-\pi)}}{2\sin(\pi\eta)} .
 \label{eq:qweight}
\end{equation}
Applying this identity to each Fourier mode of a smooth periodic function $f$, we obtain
\begin{equation}
 (R_\eta f)(\phi)=\int_0^{2\pi}q_\eta(u)f(\phi+u)\,\dd u .
 \label{eq:rotaverage}
\end{equation}
The harmonic resolvent can therefore be regarded as a weighted superposition of angular translations. Conjugation by $U_x$ gives the corresponding orbit integral
\begin{equation}
 (R_x(\eta)f)(\phi)=\int_0^{2\pi}q_\eta(u)
 e^{\ii x[\sin(\phi+u)-\sin\phi]} f(\phi+u)\,\dd u .
 \label{eq:orbit}
\end{equation}
In composing the two resolvents, let $u$ and $v$ denote the outer and inner angular translations, respectively. The outer translation contributes the phase $x[\sin(\phi+u)-\sin\phi]$, whereas the inner translation starts at $\phi+u+\Delta$ and contributes $y[\sin(\phi+u+\Delta+v)-\sin(\phi+u+\Delta)]$. Since both phases depend on the same angle $\phi$, their exponential factors combine into $\exp\{\ii\operatorname{Im}[Z(u,v)e^{\ii\phi}]\}$, where
\begin{equation}
 Z(u,v)=x(e^{\ii u}-1)+y\,e^{\ii(u+\Delta)}(e^{\ii v}-1).
 \label{eq:combinedZ}
\end{equation}
The common angular integration can now be performed by a single application of the Jacobi--Anger expansion. Writing $Z=|Z|e^{\ii\gamma}$, we have
\begin{equation}
 \exp\{\ii\operatorname{Im}[Ze^{\ii\phi}]\}=\sum_{m\in\mathbb Z}
 F_m(Z)e^{\ii m\phi},\qquad F_m(Z)=e^{\ii m\gamma}J_m(|Z|).
 \label{eq:FZ}
\end{equation}
By the umbral representation \eqref{eq:umb} and the integer-order reflection property of the Bessel functions, for $h\in\mathbb Z_{\ge0}$ we obtain
\begin{equation}
 F_h(Z)=\left(\frac{Z}{2}\right)^h\ev{c^h e^{-c|Z|^2/4}},\qquad
 F_{-h}(Z)=\left(-\frac{\overline Z}{2}\right)^h\ev{c^h e^{-c|Z|^2/4}},
 \label{eq:Fumb}
\end{equation}
with $F_m(0)=\delta_{m0}$ by continuity.

It remains to extract the required matrix element. Under the successive translations, the input mode $e_{-a}$ becomes $e^{-\ii a(\phi+u+\Delta+v)}=e^{-\ii a(u+\Delta+v)}e^{-\ii a\phi}$. Multiplication by the preceding Fourier expansion produces harmonics $e^{\ii(m-a)\phi}$, so that projection onto the output mode $e_p$ selects $m=p+a$. Furthermore, for integer $a$, $q_{\eta+a}(u)e^{-\ii au}=q_\eta(u)$. The factors $e^{-\ii au}$ and $e^{-\ii av}$ can therefore be absorbed into the two resolvent weights, yielding the addition formula
\begin{equation}
 \boxed{\begin{aligned}
 K_p^{(r,a)}(x,y,\Delta;\mu,\nu)
 &=e^{-\ii a\Delta}\int_0^{2\pi}\int_0^{2\pi}
 q_{\mu-r}(u)q_\nu(v)\,F_{p+a}(Z(u,v))\,\dd u\,\dd v .
 \end{aligned}}
 \label{eq:bivaddition}
\end{equation}
In particular, the scalar projection takes the Gaussian umbral form
\begin{equation}
 K_0^{(0,0)}(x,y,\Delta;\mu,\nu)
 =\int_0^{2\pi}\int_0^{2\pi}q_\mu(u)q_\nu(v)
 \ev{e^{-c|Z(u,v)|^2/4}}\,\dd u\,\dd v .
 \label{eq:bivgauss}
\end{equation}
This is the counterpart of \eqref{eq:mixedumb} for two successive orbit integrations. The bound $|Z|\leq2(|x|+|y|)$ ensures absolute and uniform convergence of the evaluated umbral series on the integration square, justifying termwise integration. The occurrence of a single umbral symbol deserves emphasis. The two orbit phases are combined before the Fourier projection, so the resulting coefficient involves a single Bessel function of the combined amplitude. Consequently, a single Gaussian image suffices, without requiring any factorization of products of umbral evaluations.

\paragraph{Perpendicular Maxwellian average.}
Since the two orbit integrations refer to the same particle, both Larmor arguments depend on the same perpendicular speed. With $t=v_\perp^2/(2v_T^2)$ as in Sec.~\ref{sec:maxwell}, put $x=\sqrt{2t}\,X$ and $y=\sqrt{2t}\,Y$, where $X,Y$ are fixed real parameters (including their signs). The combined amplitude then scales as $Z(u,v)=\sqrt{2t}\,Z_0(u,v)$, with
\begin{equation}
 Z_0(u,v)=X(e^{\ii u}-1)+Y e^{\ii(u+\Delta)}(e^{\ii v}-1).
 \label{eq:thermalZ}
\end{equation}
For the scalar projection, the perpendicular Maxwellian average can be performed explicitly. Indeed, since $F_0(Z)=J_0(|Z|)$, we have
\begin{align}
 \int_0^\infty e^{-t}J_0(\sqrt{2t}\,|Z_0|)\,\dd t
 &=\sum_{k=0}^\infty\frac{(-|Z_0|^2/2)^k}{(k!)^2}
       \int_0^\infty e^{-t}t^k\,\dd t\notag\\
 &=e^{-|Z_0|^2/2}.
 \label{eq:thermallaplace}
\end{align}
Thus the Maxwellian moments $k!$ cancel the umbral moments $\ev{c^k}=1/k!$, converting the umbral Gaussian into an ordinary Gaussian. Consequently,
\begin{equation}
 \boxed{\begin{aligned}
 &\int_0^\infty e^{-t}K_0^{(0,0)}(\sqrt{2t}X,\sqrt{2t}Y,\Delta;\mu,\nu)\,\dd t\\
 &\qquad=\int_0^{2\pi}\int_0^{2\pi}q_\mu(u)q_\nu(v)
 e^{-|Z_0(u,v)|^2/2}\,\dd u\,\dd v .
 \end{aligned}}
 \label{eq:bivthermal}
\end{equation}
Termwise integration is justified by absolute convergence, since the sum of the absolute integrated coefficients is $e^{|Z_0|^2/2}\leq e^{2(|X|+|Y|)^2}$ uniformly on the integration square. The weights $q_\mu,q_\nu$ are bounded there for fixed detunings off the integer spectrum.

For $Y=0$ the $v$ integration gives $1/\nu$, while $|Z_0|^2/2=X^2(1-\cos u)$, recovering, apart from the factor $1/\nu$, the linear Maxwellian average \eqref{eq:thermalnew} with $b=X^2$. For nonvanishing $X$ and $Y$, the combined Gaussian contains the cross term exhibited by
\begin{align}
 \frac{|Z_0|^2}{2}
 &=X^2(1-\cos u)+Y^2(1-\cos v)\notag\\
 &\quad+4XY\sin\frac u2\sin\frac v2\cos\!\left(\Delta+\frac{u+v}{2}\right).
 \label{eq:thermalcross}
\end{align}
This term retains the relative gyrophase dependence of the two successive orbit integrations and explains why their common Maxwellian average does not, in general, factorize into the product of two independent averages. Equations \eqref{eq:bivaddition}--\eqref{eq:thermalcross} extend the Gaussian-image construction to the angularly projected nonlinear orbit kernel; they do not by themselves evaluate the full nonlinear susceptibility tensor.

\section{Bessel functions and nonpolynomial monomiality}
\label{sec:mono}

The operational summation formulae of Sec.~\ref{sec:fixed} exploit a raising structure on the Tricomi--Bessel family. This motivates a natural algebraic question: can a related family reproduce the monomiality principle, not merely a shift of the order? In its conventional formulation a monomial-like family $f_n$ satisfies $\widehat M f_n=f_{n+1}$ and $\widehat P f_n=nf_{n-1}$, in analogy with $x x^n=x^{n+1}$ and $\partial_x x^n=nx^{n-1}$. The polynomial realization belongs to the general framework of Appell--Sheffer and umbral methods \cite{roman}; the Bessel example below supplies a nonpolynomial family with a simple integro-differential realization.

Let the variable now be $w$ and introduce the rescaled Tricomi--Bessel family
\begin{equation}
 f_n(w)=w^n C_n(w)=w^{n/2}J_n(2\sqrt w)
 =\sum_{k\geq0}\frac{(-1)^k w^{n+k}}{k!(n+k)!},\qquad n=0,1,\ldots.
 \label{eq:fn}
\end{equation}
From the series, the two distinct derivative relations are
\begin{equation}
 D C_n(w)=-C_{n+1}(w),\qquad D\equiv\partial_w,
 \label{eq:DC}
\end{equation}
and
\begin{equation}
 D f_n(w)=f_{n-1}(w),\qquad n\geq1 .
 \label{eq:Df}
\end{equation}
The second relation suggests that the raising can be implemented by the negative-order derivative (i.e., integration) with a specified lower boundary. Following the differ-integral notation of Dattoli and Licciardi \cite{dl}, define the inverse derivative by
\begin{equation}
 D^{-1}F(w)\equiv\int_0^w F(v)\,\dd v .
 \label{eq:negative}
\end{equation}
This is a definite, not indefinite, primitive: $DD^{-1}F=F$ but $D^{-1}DF=F-F(0)$. Thus it is crucial to specify the boundary condition. Since $f_{n+1}(0)=0$ for every $n\geq0$, Eq.~\eqref{eq:Df} gives
\begin{equation}
 \widehat M\equiv D^{-1},\qquad
 \widehat M f_n=f_{n+1}.
 \label{eq:Raising}
\end{equation}
To obtain a lowering operator with the additional factor $n$, the series \eqref{eq:fn} gives
\begin{equation}
 w f_n''(w)+(1-n)f_n'(w)+f_n(w)=0.
 \label{eq:fode}
\end{equation}
Indeed, for each power of $w$ the derivative part cancels the preceding term of the series. In the form $\big(DwD+1\big)f_n=nDf_n$, Eq.~\eqref{eq:fode} suggests the choice
\begin{equation}
 \widehat P=DwD+1.
 \label{eq:Lowering}
\end{equation}
The resulting lowering identity is
\begin{equation}
 \widehat P f_n=n f_{n-1},\qquad n\geq1,
 \label{eq:down}
\end{equation}
with the separate vacuum condition
\begin{equation}
 f_0(w)=J_0(2\sqrt w),\qquad \widehat P f_0=0.
 \label{eq:vacuum}
\end{equation}
We can check the commutator directly. For a smooth function $F$ at $w=0$,
\begin{align}
 (DwD)D^{-1}F&=F+w F',\\
 D^{-1}(DwD)F&=wF'-(wF')\big|_{w=0}=w F'.
\end{align}
The identity part of $\widehat P$ commutes with $D^{-1}$. Consequently
\begin{equation}
 [\widehat P,\widehat M]=1
 \label{eq:weyl}
\end{equation}
on the invariant linear span of the $f_n$, and more generally on smooth functions at the origin on a finite interval. The corresponding number operator satisfies
\begin{equation}
 \widehat N f_n\equiv\widehat M\widehat P f_n=n f_n.
 \label{eq:number}
\end{equation}
The $f_n$ are linearly independent because their series start with distinct powers $w^n/n!$. The map $T:w^n\mapsto f_n$ is therefore a linear isomorphism between the polynomial space and their finite linear span; on that span $\widehat M=T wT^{-1}$ and $\widehat P=TDT^{-1}$. This establishes the algebraic meaning of nonpolynomial monomiality.

Our example has a genuine vacuum annihilated by $\widehat P$, despite $f_0$ being a Bessel function rather than a constant. It should accordingly be distinguished from constructions in which the member with zero index is not annihilated by the lowering operator. The existence of formal raising and lowering rules for fractional or negative indices does not by itself ensure that $D^{-1}$ with lower limit zero realizes them: boundary and convergence conditions must be reconsidered. The present integer-index Bessel realization also gives a generating function,
\begin{equation}
 \sum_{n\geq0}\frac{t^n}{n!}f_n(w)=e^{tD^{-1}}f_0(w),
 \label{eq:monoGF}
\end{equation}
where the repeated integral operator acts on the Bessel vacuum. This returns us to the original idea of expressing Bessel summations by an elementary function of an operator acting on a single seed. Unlike \eqref{eq:directkap}, the seed and the operator here do not themselves depend on the summation index.

\section{Discussion and Conclusions}

The present investigation draws together three different, but correlated, operational viewpoints on the theory of Bessel functions. In the first, the reciprocal gamma evaluation functional maps Gaussian powers into Bessel coefficients. The multiplication theorem is reduced to exponential factorization, and the addition theorem to Gaussian factorization supplemented by a finite Vandermonde convolution. The latter step explains precisely when a single umbral symbol can give rise to a product of Bessel functions; it also clarifies why, as a rule, independently evaluated products require independent symbols.

The second viewpoint, related to the fixed-argument operational summations of Dattoli, Migliorati and Srivastava \cite{dms}, associates the summation function with an evolution operator or its resolvent acting on a Tricomi seed. The higher-order Hermite and truncated-exponential polynomials arise from this action. In this context the umbral Gaussian provides a particularly concise representation of the generalized Tricomi functions. This machinery, however, must not be identified uncritically with the Kapteyn problem: the dependence of both order and argument on $n$ introduces a nonlinear phase mechanism which is not eliminated by ordinary shifts.

The inverse Kepler map provides a classical framework for scalar Kapteyn sums \cite{watson,colwell,tautz} and for multiharmonic extensions \cite{dtlm}. By viewing the inverse Kepler Jacobian as a Fourier series of Bessel amplitudes, we recover the first-kind identities and some weighted variants. The difference between pointwise and quadratic functionals of the same inverse map accounts for the distinct singularities of first- and second-kind sums. In the second-kind problem the addition theorem yields a symbolic Jacobi theta representation (cf.~\cite{ww,lawden}), including its weighted extensions. Independently, Parseval's identity gives the closed scalar quadratic sum, the generalized multivariable integral, and the mean-square derivative formula. Partial fractions and Cauchy's formula \cite{ahlfors,gr} show how this formalism leads to concrete evaluations, including the radical two-variable expression and the higher-harmonic root construction. These expressions have natural checks in the ordinary one-variable limit.

The treatment of the Lerche--Newberger sum provides a further connection between the addition theorem and the harmonic resolvent. For equal arguments, gamma moments combine with the generalized Vandermonde convolution to give a product of opposite-order Bessel functions; for unequal arguments the result is an integral with a single umbral Gaussian kernel. The approach also reproduces the Anger identity and provides weighted, thermally averaged and multiharmonic resolvent sums. The same circle resolvent generates the angular projections of the linear orbit kernel. When the two Larmor phases coincide, the nonlinear projection reduces to a divided difference of Turkin's functions; its limit at equal detunings recovers the squared harmonic denominator in \eqref{eq:newweights}. For distinct phases, the addition theorem \eqref{eq:bivaddition} combines the two orbit phases before the common Fourier projection. A single reciprocal-gamma umbral image then suffices, and its common perpendicular Maxwellian average produces the Gaussian in \eqref{eq:bivthermal}. The cross term in \eqref{eq:thermalcross} preserves the relative gyrophase dependence and makes the nonfactorization of the two orbit averages explicit. These are mathematical tools for the harmonic part of the linear and first nonlinear plasma response, rather than a new model of the susceptibility tensor. The remaining velocity integrals and causal prescriptions must be handled independently.\par Finally, the operational approach to monomiality is corroborated by the Tricomi--Bessel realization with the integration operator $D^{-1}$ as raising operator and the nonpolynomial Bessel function of order zero as true vacuum. The Weyl commutator is exact on the specified invariant space, providing a simple nonpolynomial realization of the same operator algebra as the ordinary monomial family.

The central message of the article is one of methodological complementarity. The umbral correspondence establishes formal links between Bessel functions, Gaussian images, polynomial families and theta sums; Fourier analysis and complex-variable methods make the relevant convergence and analytic evaluation explicit. Future developments could address mixed-product Kapteyn series, more general phase weights, and analytic continuation when the phase map ceases to be a diffeomorphism. The latter problem requires new methods, since the positivity hypothesis is central to the present derivation. We have distinguished recovered classical or previously published results from the operational reformulation and extensions, without claiming priority for the latter in the absence of an exhaustive literature comparison.

\medskip
\noindent\textbf{Author Contributions:} Giuseppe Dattoli, Subuhi Khan, and Roberto Ricci contributed equally to this work and to the preparation of the manuscript. All authors have read and agreed to the submitted version of the manuscript.

\noindent\textbf{Data Availability Statement:} The work is theoretical. The analytical results, definitions, and the formulae used to generate the figures are contained in the article. No experimental datasets were used.

\noindent\textbf{Acknowledgments:} During the preparation of this manuscript, ChatGPT (OpenAI; GPT-6.2) was used in this revision to assist with drafting, editing, LaTeX preparation and checking selected mathematical identities. The authors have reviewed and edited the output and take full responsibility for the content of this manuscript.

\end{document}